\documentclass[a4paper]{amsart}
\usepackage{amsmath}
\usepackage{amsthm}
\usepackage{amsfonts,amssymb,mathrsfs}
\usepackage{upgreek}
\usepackage[a4paper, hmargin=3.5cm, vmargin=2.8cm]{geometry}
\usepackage{enumitem}
\usepackage{hyperref}
\usepackage{aligned-overset}

\title[Displacement convexity in electromagnetic optimal transport]{Displacement convexity in electromagnetic optimal transport on Lorentzian manifolds}
\author{Rotem Assouline}
\address{Department of Mathematics, Massachusetts Institute of Technology, Cambridge, MA 02139, USA}
\email{rotem\_a@mit.edu}
\author{Davide Manini}
\address{Fakultät für Mathematik, Universität Wien, Oskar-Morgenstern-Platz 1, 1010 Wien, Austria}
\email{davide.manini@univie.ac.at}
\date{November 30, 2026}

\newenvironment{declaration}[1]{%
  \setlength{\parindent}{0em}%
  \setlength{\parskip}{-0.0mm}%
  \par%
  \vskip 1mm\footnotesize\textbf{#1.}\;\;}{\par}

\setlist[enumerate]{label={(\roman*)}}

\newcommand{\I}{\mathcal{I}}
\newcommand{\coupling}{\Pi}
\newcommand{\mmz}{\mathscr{G}}
\newcommand{\mm}{\mathfrak{m}}
\newcommand{\CD}{\mathsf{CD}}

\newcommand{\vacuumper}{\epsilon_0}
\newcommand{\trueEMfield}{\mathcal{F}}
\newcommand{\elementarycharge}{e}

\DeclareMathOperator{\Riem}{Riem}
\DeclareMathOperator{\Scal}{Scal}
\DeclareMathOperator{\Vol}{Vol}
\DeclareMathOperator{\tr}{Tr}
\DeclareMathOperator{\Hess}{Hess}
\DeclareMathOperator{\Ric}{Ric}
\DeclareMathOperator{\Ent}{Ent}
\newcommand{\eps}{\varepsilon}
\newcommand{\vphi}{\varphi}
\DeclareMathOperator{\Len}{Len}
\DeclareMathOperator{\id}{id}
\renewcommand{\div}{{ \rm div}}
\DeclareMathOperator{\supp}{supp}

\DeclareMathOperator{\Id}{Id}

\newcommand{\de}{\mathrm{d}}

\newcommand{\RR}{\mathbb{R}}

\newcommand{\rt}{\mathrm{t}}
\newcommand{\transp}{\mathrm{t}}
\newcommand{\rT}{\mathrm{T}}
\newcommand{\cc}{\mathrm{c}}
\newcommand{\rS}{\mathrm{S}}
\newcommand{\xx}{\mathrm{x}}
\newcommand{\yy}{\mathrm{y}}
\newcommand{\zz}{\mathrm{z}}

\newcommand{\cL}{\mathcal{L}}
\newcommand{\cX}{\mathcal{X}}

\newcommand{\bB}{\mathbf{B}}
\newcommand{\bE}{\mathbf{E}}
\newcommand{\bj}{\mathbf{j}}
\newcommand{\bZ}{\mathbf{z}}
\newcommand{\bv}{\mathbf{v}}

\newcommand{\sP}{\mathscr{P}}

\newcommand{\Prob}{\mathcal{P}}

\newtheorem{theorem}{Theorem}[section]
\newtheorem{lemma}[theorem]{Lemma}
\newtheorem{proposition}[theorem]{Proposition}

\theoremstyle{definition}
\newtheorem{definition}[theorem]{Definition}
\newtheorem{remark}[theorem]{Remark}
\newtheorem*{remark*}{Remark}
\newtheorem*{remarks*}{Remarks}

\begin{document}
\begin{abstract}
    We study optimal transport on a globally hyperbolic Lorentzian manifold with cost induced by the Lagrangian of a charged particle in an exact electromagnetic field.
    We establish equivalence between displacement convexity of entropy along $L^1$ displacement interpolations and lower bounds on a quantity combining the Ricci curvature of the metric with invariants of the field.
    In Minkowski spacetime, our result implies that displacement convexity holds in a source-free magnetic field when the transported particles do not move too fast with respect to the reference frame in which
    the field is purely magnetic,
    and that the magnitude of a point charge can be read off from displacement convexity
    in the electric field it generates.
    For a background field in Minkowski spacetime generated by a fluid with nonvanishing
    charge density, we show that displacement convexity can be used to detect the sign of this density,
    provided that one is allowed to vary the charge-to-mass ratio of the transported particles.
\end{abstract}

\maketitle

\section{Introduction}\label{sec:intro}

    The characterization of lower Ricci curvature bounds via optimal transport,
    originating in the works of McCann~\cite{mccann1997convexity}, Sturm~\cite{St06-2,St06}, and Lott{--}Villani~\cite{LoVi09},
    has led to a rich theory of lower Ricci curvature bounds and their consequences in a variety of geometric settings~\cite{BaRi19,BarilariMondinoRizzi26,Ohta09a,Ohta21,AmGiSa14},
    and enabled the adaptation of techniques and results from classical Riemannian geometry to non-smooth metric measure spaces satisfying synthetic curvature-dimension bounds.

    \medskip
    Recently, increasing attention has been devoted to the analogous theory on Lorentzian manifolds,
    starting from works of McCann~\cite{McCann20} and Cavalletti{--}Mondino~\cite{CavallettiMondino24};
    for subsequent developments see~\cite{Braun23,MondinoSuhr22,BraunOhta24,BraunMcCann24,BeranBraunCalistiGigliMcCannEtAl24}, the survey~\cite{CavallettiMondino22a}, and references therein.
    The above works can be seen as studying optimal transportation under the influence of \emph{gravity}; our goal in the present work is to introduce \emph{electromagnetism}.

    \medskip
    We consider optimal transport on Lorentzian manifolds endowed with an exact electromagnetic field,
    and characterize combinations of metrics and fields which exhibit displacement convexity of entropy along displacement interpolations for the cost induced by the electromagnetic Lagrangian.
    Already in Minkowski spacetime, this is a setting which, to our knowledge, has not been studied before.
    Displacement convexity for Tonelli Lagrangians has been the subject of several previous works~\cite{Ohta+2014,lee2013displacement,Yang23,Assouline24}.
    An analytical-mechanics approach to the Lorentzian optimal transport problem was used in~\cite{McCann20,BraunGigliMcCannOhanyanSaemann26,BeranBraunCalistiGigliMcCannEtAl24},
    and we shall use a similar Lagrangian.
    A different connection between optimal transport and the Born{--}Infeld and Maxwell equations was demonstrated by Brenier~\cite{Brenier01,Brenier03,Brenier04,Brenier08}.

    \subsection{Optimal transport in an electromagnetic field}
    Let $(M,g)$ be a Lorentzian manifold and let $A$ be a one-form on $M$, which will play the role of a vector potential for an electromagnetic field
    \[
        F : = \de A.
    \]

    A test particle of unit charge and mass moving in the electromagnetic field $F$ is described by a unit-speed timelike curve $\gamma$ solving the Lorentz force equation
    \begin{equation}\label{eq:LF0}
        \nabla_{\dot\gamma}\dot\gamma = F^\sharp \dot\gamma,
    \end{equation}
    where $F^\sharp$ is the $(1,1)$-tensor defined by $\langle \,\cdot\,, F^\sharp \,\cdot\,\rangle  = F$.
    The Lorentz force equation is the Euler{--}Lagrange equation for the electromagnetic Lagrangian obtained by incorporating the potential $A$ into the Lorentzian Lagrangian, see Section~\ref{sec:Lagrangian}.
    If $\gamma : [0,\ell] \to M$ is a future-directed unit-speed curve minimizing the action
    \begin{equation}\label{eq:action-intro}
        \int_0^\ell \bigl[-|\dot\gamma(\tau)| - A(\dot\gamma(\tau))\bigr]\,\de\tau
    \end{equation}
    among all future-directed causal curves joining its endpoints, then $\gamma$ is a solution to the Lorentz force equation~\eqref{eq:LF0}.

    \medskip
    We briefly describe our notion of a displacement interpolation;
    for detailed definitions, see Section~\ref{sec:dc}.
    For $x_0,x_1 \in M$, we write $x_0\ll x_1$ if there exists a future-directed timelike curve joining $x_0$ to $x_1$,
    and set $\I : = \{(x_0,x_1) \in M \times M \colon x_0\ll x_1\}$.
    Let $\sP_\ll$ be the collection of pairs $(\mu_0,\mu_1)$ of absolutely continuous
    Borel probability measures such that $\supp\mu_0\times\supp\mu_1 \Subset \I$.
    We further restrict to a subcollection $\sP_A \subseteq \sP_\ll$ of pairs for which no null geodesic
    joining a point of $\supp\mu_0$ to a point of $\supp\mu_1$ is action-minimizing;
    the two classes coincide whenever no two chronologically related points are joined by a null geodesic,
    and in particular in Minkowski spacetime.

    \medskip
    For $x_0,x_1 \in M$, we define the cost $\cc(x_0,x_1)$ to be the infimum of~\eqref{eq:action-intro} over all future-directed timelike curves $\gamma : [0,\ell] \to M$ joining $x_0$ to $x_1$, with $\inf\varnothing = +\infty$.
    Given probability measures $\mu_0,\mu_1$ on $M$, a map $\rT : M \to M$ is called an \emph{optimal transport map} from $\mu_0$ to $\mu_1$ if it minimizes $\int_M \cc(x,\rT(x))\,\de\mu_0(x)$ among all maps pushing forward $\mu_0$ to $\mu_1$.

    \medskip
    For a future-directed unit vector $v$, denote by $\gamma_v$ the solution to~\eqref{eq:LF0} with $\dot\gamma(0) =v$.
    A family $(\mu_\lambda)_{0 \le \lambda \le 1}$ of absolutely continuous probability measures on $M$
    with $(\mu_0,\mu_1)\in\sP_A$ is called a \emph{displacement interpolation} if it takes the form
    \[
        \mu_\lambda = (\rT_\lambda)_\sharp\mu_0
        \qquad\text{where}\qquad
        \rT_\lambda(x) = \gamma_{V_0\vert_x}(\lambda\ell(x)), \qquad 0 \le \lambda \le 1,
    \]
    where $V_0$ is a future-directed unit vector field on $\supp\mu_0$
    and $\ell : \supp\mu_0 \to [0,\infty)$ is a function such that
    for $\mu_0$-almost every $x$, the curve $\gamma_{V_0\vert_x}$ is action-minimizing on $[0,\ell(x)]$,
    and $\rT_1$ is an optimal transport map from $\mu_0$ to $\mu_1$.
    We call $\ell$ the \emph{duration function},
    and denote by $\dot\mu_\lambda$ the pushforward of $\mu_0$ under the map $x \mapsto \dot\gamma_{V_0\vert_x}(\lambda\ell(x))$.
    
    \medskip
    A displacement interpolation with given endpoints need not be unique;
    we distinguish a canonical one, the \emph{monotone} displacement interpolation (Definition~\ref{def:di};
    cf.~\cite{FeMc02,FeMc02b,BernardBuffoni06}).
    We show in the companion paper~\cite{AssoulineManini} that for every $(\mu_0,\mu_1) \in \sP_A$
    there exists a unique monotone displacement interpolation between $\mu_0$ and $\mu_1$.

    \medskip
    Multiplying the field $F$ by a parameter $s \in \RR$ has the same effect on the equations of motion as multiplying the charge-to-mass ratio by $s$ while keeping the field $F$ fixed.
    Thus we refer to displacement interpolations corresponding to the electromagnetic potential $sA$
    as \emph{displacement interpolations for the charge-to-mass ratio $s$}.
    If $(\mu_0,\mu_1) \in \sP_\ll$ then $(\mu_0,\mu_1) \in \sP_{sA}$ for all $|s|$ sufficiently small~\cite{AssoulineManini},
    so there exists a unique monotone displacement interpolation $(\mu_\lambda^s)$
    for the charge-to-mass ratio $s$ joining $\mu_0$ to $\mu_1$.

    \subsection{Displacement convexity}
    Our main result is an equivalence between displacement convexity of entropy along displacement interpolations for the electromagnetic cost and lower bounds on the function
    \[
        \Ric_F: SM \to \RR, \qquad \Ric_F : = \Ric +\,\delta F + \tfrac14 \langle F,F\rangle  -  \tfrac12F^2 ,
    \]
    where $SM \subseteq TM$ denotes the set of future-directed timelike unit tangent vectors.
    Here $\Ric$ is the Ricci curvature of the metric $g$, $\delta$ is the codifferential, and $F^2 := \langle  \,\cdot\,,F^\sharp F^\sharp\,\cdot\,\rangle $, see Section~\ref{sec:bochner}.
    All four terms in the definition of $\Ric_F$ are viewed as functions on the future-directed unit tangent bundle $SM$.
    Note that, although the cost $\cc$ depends on the choice of the potential $A$,
    the quantity $\Ric_F$ is \emph{gauge invariant}, i.e.\ it depends only on $F=\de A$.

    \medskip
    The quantity $\Ric_F$ coincides with the Ricci curvature of a Kaluza{--}Klein-type metric on $M\times S^1$, evaluated at a null lift, see Remark~\ref{rem:Kaluza-Ricci} and Appendix~\ref{app:KK}.
    In general, the function $-\tfrac12\left(|\cdot|_g + A\right)^2$ is not a Lorentz{--}Finsler structure in the sense of~\cite{LuMinguzziOhta21}, so $\Ric_F$ is not a special case of the weighted Ricci curvature introduced there, see Remark~\ref{rem:RandersRicci}.

    \medskip
    The \emph{relative entropy} of an absolutely continuous measure $\mu = f\,\Vol_g$ with respect to the Lorentzian volume measure $\Vol_g$ is defined by
    \[
        \Ent[\mu] : = \int_M\log f \, \de\mu = \int_M f\log f \, \de\Vol_g,
    \]
    and differs by a sign from the Boltzmann{--}Shannon entropy $-\int f\log f$.
    For a monotone displacement interpolation $(\mu_\lambda)_{0 \le \lambda \le 1}$ and $k \in \RR$, we say that \emph{$\Ent$ is $k$-displacement convex} along $(\mu_\lambda)$ if
    \[
        \Ent[\mu_\lambda]
        \le
        (1-\lambda)\Ent[\mu_0]
        +
        \lambda\Ent[\mu_1]
        -
        \frac{k}{2} \cdot \lambda(1-\lambda) \cdot \int_M\ell^2\,\de\mu_0
        \qquad \text{for all $0 \le \lambda \le 1$,}
    \]
    where $\ell$ is the duration function of $(\mu_\lambda)$. When $k = 0$ we simply say that $\Ent$ is \emph{displacement convex} along $(\mu_\lambda)$.

    \begin{theorem}\label{thm:main}
        Let $(M,g)$ be a globally hyperbolic, time-oriented Lorentzian manifold, let $A$ be a one-form on $M$, and let $F = \de A$.
        Then for every relatively open set $B \subseteq SM$ and every $k \in \RR$, the following are equivalent:
        \begin{enumerate}
            \item\label{item:main-ricci} $\Ric_F \ge k$ on the set $B$.
            \item\label{item:main-convexity} $\Ent$ is $k$-displacement convex along every monotone displacement interpolation $(\mu_\lambda)$ for which $\dot\mu_\lambda(B) = 1$ for all $0 \le \lambda \le 1$.
        \end{enumerate}
    \end{theorem}

    Theorem~\ref{thm:main} is formulated for a subset $B$ of the future-directed unit tangent bundle $SM$,
    since $\Ric_F$ is often unbounded from below on $SM$, see Lemma~\ref{lem:not-NEC-implies-not-SEC} and Remark~\ref{rem:RicFunbounded}.
    For a formulation of Theorem~\ref{thm:main} with an arbitrary reference measure, see Theorem~\ref{thm:DC}.
    When $A = 0$, Theorem~\ref{thm:main} recovers (the $L^1$ version of) the characterization of the strong energy condition via displacement convexity~\cite{McCann20,CavallettiMondino24}.

    \subsection{Electromagnetic fields in Minkowski spacetime}
    Let us now state some consequences of Theorem~\ref{thm:main} in Minkowski spacetime.
    Given a future-directed unit timelike vector field $Z$ on a Lorentzian manifold $M$ and a vector $v \in SM$,
    the \emph{speed of $v$ relative to $Z$} is defined by $\sqrt{1-\langle v,Z\rangle^{-2}}$, i.e., the ratio of the spatial to the temporal component of $v$ in any orthonormal basis containing $Z$.

    \begin{theorem}[Displacement convexity in a source-free magnetic field]\label{thm:intro-magnetic}
        Let $(M,g) : = (\RR^{1,3},\de\rt^2 - \de\mathrm{x}^2 -\de\mathrm{y}^2 - \de\mathrm{z}^2)$ be Minkowski spacetime,
        and suppose that $F=\de A$ is purely magnetic with respect to $\partial_{\rt}$, and source-free:
        \[
            \iota_{\partial_{\rt}}F \equiv 0, \qquad \delta F \equiv 0.
        \]

        Then $\Ent$ is displacement convex along every monotone displacement interpolation $(\mu_\lambda)$ such that $\dot\mu_0$-almost every $v \in SM$ has speed less than $1/\sqrt2$ relative to $\partial_\rt$.
    \end{theorem}

    Interestingly, the speed bound $1/\sqrt 2$ is the same for \emph{any} source-free magnetic field. In Section~\ref{sec:mink}, when we compute $\Ric_F$ for source-free magnetic fields in Minkowski spacetime and prove Theorem~\ref{thm:intro-magnetic}, it will become evident that the constant $1/\sqrt2$ is optimal.

    \medskip
    By applying Theorem~\ref{thm:main} to electric fields generated by point charges, we find that the magnitude of the charge can be read off from displacement convexity.
    \begin{theorem}[Displacement convexity detects the magnitude of point charges]\label{thm:intro-coulomb}
        Let $(M,g) : = (\RR\times(\RR^3\setminus\{0\}),\de\rt^2 - \de\mathrm{x}^2 -\de\mathrm{y}^2 - \de\mathrm{z}^2)$, let $q_0 \in \RR$, and consider the Coulomb potential and field
        \[
            A = \frac{q_0}{r}\,\de\rt \qquad \text{and} \qquad F = \de A = -\frac{q_0}{r^2}\,\de r\wedge \de \rt, \qquad \text{where $r = \sqrt{\xx^2+\yy^2+\zz^2}$.}
        \]
        
        For a tangent vector $v$, write $\bv_\perp : = v - \de \rt(v)\,\partial_\rt - \de r(v)\,\partial_r$
        for the spatial component of $v$ orthogonal to $\partial_r$, and denote by $v_\perp$ the Euclidean norm of $\bv_\perp$.
        For $r_1 > 0$ and $\sigma > 0$, write $U_{r_1} : = \{r > r_1\}$ and $B_{r_1,\sigma} := \left\{ v \in SU_{r_1} \;:\; v_\perp < \sigma \right\}$.

        \medskip
        Then for every $Q \ge 0$, the following are equivalent:
        \begin{enumerate}
            \item\label{item:coulomb-charge} $|q_0| \le Q$.
            \item\label{item:coulomb-convexity} $\Ent$ is $k(Q,r_1,\sigma)$-displacement convex along every monotone displacement interpolation $(\mu_\lambda)$ such that $\dot\mu_\lambda(B_{r_1,\sigma}) = 1$ for all $\lambda\in[0,1]$, where
                  \[
                      k(Q,r_1,\sigma) = -\frac{Q^2}{r_1^4}\left(1+\frac{\sigma^2}{2}\right).
                  \]
        \end{enumerate}
    \end{theorem}

    \begin{remark*}
        It follows from Theorem~\ref{thm:intro-coulomb} that $\Ent$ is $-q_0^2/r_1^4$-displacement convex
        along displacment interpolations which are purely radial, 
        i.e.\ for which $\dot\mu_\lambda(\{v_\perp = 0\}) = 1$ for all $0\le \lambda \le 1$
        (or equivalently for $\lambda = 0$, since this property is preserved along trajectories).
        Since this is not an open condition on the velocity, we did not state the theorem in this form.
    \end{remark*}

    We define the \emph{current} to be the one-form 
    \[
        J := -\delta F.
    \]

    In Minkowski spacetime we can write $J^\sharp = \rho\,\partial_\rt + \bj$, where the function $\rho : \RR^{1,3} \to \RR$ is the \emph{charge density} and the vector field $\bj$, tangent to $\RR^3$, is the \emph{current density}.
    
    \medskip
    Assume that the field is generated by a fluid of massive charged particles all of whose charges have the same sign. 
    Then the charge density $\rho$ does not vanish, and the current density is $\bj = \rho\,\bZ$, where $\bZ$ is the velocity of the charges, so that $|\bZ| < 1$.
    Our next result shows that, in this situation, by considering
    displacement interpolations in which the test particles have small charge-to-mass ratios and move slowly relative to the rest frame of the fluid,
    one can read off the sign of the charge density from displacement convexity.
    A more general result is stated in Theorem~\ref{thm:current}.

    \begin{theorem}[Displacement convexity detects the sign of the charge density]\label{thm:intro-current}
        Let $(M,g) : = (\RR^{1,3},\de\rt^2 - \de\mathrm{x}^2 -\de\mathrm{y}^2 - \de\mathrm{z}^2)$ be Minkowski spacetime and let $U \subseteq M$ be a bounded open set.
        Write $J^\sharp = \rho\,\partial_\rt + \bj$, and suppose that
        \[
            \rho \ne 0 \qquad \text{and} \qquad \bj = \rho\,\bZ \qquad \text{on $\overline U$}
        \]
        for some vector field $\bZ$ tangent to $\RR^3$ with $|\bZ| < 1$.
        Denote by $Z : = (\partial_\rt + \bZ)/|\partial_\rt + \bZ|$ the rest frame of the charges, i.e., the future-directed unit vector field proportional to $J^\sharp$, and fix $0 < \sigma < 1$.
        Then the following are equivalent:
        \begin{enumerate}
            \item\label{item:current-sign} $\rho > 0$ (resp.\ $\rho < 0$) on $\overline U$.
            \item\label{item:current-convexity} There exists $s_0 > 0$ such that for all $-s_0 < s \le 0$ (resp.\ $0 \le s < s_0$), $\Ent$ is displacement convex along every monotone displacement interpolation $(\mu_\lambda)_{0 \le \lambda \le 1}$ for the charge-to-mass ratio $s$ such that $\mu_\lambda(U) = 1$ and $\dot\mu_\lambda$-almost every $v \in SM$ has speed less than $\sigma$ relative to $Z$ for every $0 \le \lambda \le 1$.
        \end{enumerate}
    \end{theorem}

    \subsection{On the proof}
    The proof of the implication~\ref{item:main-ricci}$\implies$\ref{item:main-convexity} in Theorem~\ref{thm:main} is by Klartag's \emph{needle decomposition} method~\cite{Kl17}.
    In our companion paper~\cite{AssoulineManini} we construct a needle decomposition
    adapted to a pair $(\mu_0,\mu_1) \in \sP_A$ as part of a more general result on
    needle decomposition for extended-real-valued Lagrangians.
    The needle decomposition result in~\cite{AssoulineManini} also provides
    a description of the needle densities in terms of solutions to the Hamilton{--}Jacobi equation;
    together with the Bochner inequality (Proposition~\ref{prop:Bochner}),
    this shows that the assumption $\Ric_F \ge k$ implies a curvature-dimension
    condition for the needles, and the rest of the proof proceeds as in previous works~\cite{Kl17,Ohta17,CavallettiMondino24,Assouline24}.

    \medskip
    Despite the fact that $\Ric_F$ coincides with the Ricci curvature of a Lorentzian metric on $M\times S^1$ in certain null directions, existing results on displacement convexity
    under Ricci curvature bounds in the Lorentzian setting cannot be used
    directly to prove Theorem~\ref{thm:main}, since $\mu_0$ and $\mu_1$
    are measures on $M$. 
    It might be possible to devise a procedure for lifting $\mu_0$ and $\mu_1$
    to measures on the Kaluza{--}Klein bundle and then use
    Lorentzian optimal transport there, but we do not see an obvious way of doing so
    (and did not pursue this approach).

    \subsection{Organization of the paper}
    In Section~\ref{sec:em} we give background on electromagnetic
    fields on Lorentzian manifolds and derive an electromagnetic Bochner inequality from the Raychaudhuri equation.
    In Section~\ref{sec:dc} we introduce the optimal transport
    problem for the electromagnetic cost and prove Theorem~\ref{thm:main}.
    In Section~\ref{sec:mink} we compute $\Ric_F$ for electromagnetic fields in Minkowski spacetime and prove Theorems~\ref{thm:intro-magnetic},~\ref{thm:intro-coulomb} and~\ref{thm:intro-current}.
    In the appendix we relate $\Ric_F$ to the
    Ricci curvature of the Kaluza{--}Klein metric.

    \begin{declaration}{Acknowledgements}
    Part of this work was carried out while R.\ A.\ was supported by the Fondation Sciences Mathématiques de Paris (FSMP) and the Rothschild Fellowship (Yad Hanadiv).

    The research leading to these results is part of a project that
    has received funding from the European Research Council (ERC)
    under the European Union's Horizon 2020 research and innovation
    programme (grant agreement No 101001677).

    D.\ M.\ is supported by the Austrian Science Fund (FWF) [grant
    DOI \href{https://doi.org/10.55776/EFP6}{10.55776/EFP6}].
    \end{declaration}
    \begin{declaration}{Use of AI tools}
    The authors started working on this project in summer 2025.
    From spring 2026 onward the authors used AI agents, first for
    editorial tasks (e.g., bulk changes of notation) and later to check proofs and to suggest simplifications.
    Most of the mathematical content was in place before the dramatic improvement in mathematical capabilities of AI tools during summer-fall 2026.
    \end{declaration}
    \begin{declaration}{License}
    For open-access purposes, this work is licensed under a
    \href{https://creativecommons.org/licenses/by/4.0/deed.en}{``CC BY
      4.0''} license.
    \end{declaration}

\section{Electromagnetism on Lorentzian manifolds}\label{sec:em}

\subsection{Preliminaries}

        Let $(M,g)$ be an $n$-dimensional ($n \ge 2$) Lorentzian manifold
        of signature $(+ - \cdots -)$
        which is time-oriented, i.e., endowed with a timelike vector field $Z$.
        In the sequel we use the notation $\langle \cdot,\cdot\rangle $
        for the inner product induced by $g$ on tensors of any kind.
        
        \medskip
        A tangent vector $v \in TM$ is said to be \emph{timelike} if $\left<v,v\right> > 0$, \emph{null} if $\left<v,v\right> = 0$ and $v \ne 0$, \emph{causal} if it is either timelike or null,
        and \emph{spacelike} if $\langle v,v\rangle < 0$.
        A causal vector $v$ is \emph{future-directed} if $\left<Z,v\right> > 0$, and \emph{past-directed} if $\left<Z,v\right> < 0$.
        Similarly, a covector $p \in T^*_xM$ is timelike, null or causal according to the sign of $\left<p,p\right>$, and future- (resp.\ past-) directed if $p(Z) > 0$ (resp.\ $p(Z) < 0$).
        For any $v \in TM$ we write $|v| := \sqrt{|\langle v,v\rangle|}$, and similarly for covectors.
        A piecewise-$C^1$ curve $\gamma:[0,\ell] \to M$ is said to be
        \emph{timelike}, or \emph{chronological} (resp.\ \emph{causal}),
        if $\dot\gamma(\tau)$ is timelike (resp.\ causal) and
        future-directed, for all $\tau\in [0,\ell]$.
        
        \medskip
        We now recall a few well-known facts in differential geometry.
        We denote by $\sharp$ the musical isomorphism that raises
        the first index, and
        by $\flat$ its inverse.
        For a $(1,1)$ tensor $A$ we define its adjoint $A^\dagger$ by
        the relation
        $\langle AX,Y\rangle = \langle X,A^\dagger Y\rangle $, and for
        a $(2,0)$-tensor $T$ we define its transposition $T^\transp$ by
        $T^\transp(X,Y) := T(Y,X)$.
        The inner product on $(1,1)$-tensors and on $(2,0)$-tensors
        is then given by
        \begin{equation}
            \label{eq:scalar-product-definition}
            \langle A,B\rangle  : = \tr(A^\dagger B)
            \qquad
            \text{ and }
            \qquad
            \langle T,S\rangle  : = \langle T^\sharp,S^\sharp\rangle
            ,
        \end{equation}
        respectively.
        For a $1$-form $\omega$, it holds that
        \begin{equation}
            \label{eq:facts-differential-geometry}
            \de\omega = \nabla\omega - (\nabla\omega)^\transp
            ,
            \quad
            \nabla\omega - \tfrac{1}{2} \de\omega
            \,\,
            \text{ is symmetric,}
            \quad
            \text{and}
            \quad
            \langle \nabla\omega,\de\omega\rangle =
            \tfrac{1}{2}\langle\de\omega,\de\omega\rangle
            .
        \end{equation}
            We recall Bochner's identity for Lorentzian (or
            Riemannian) manifolds: for any tangent vector field $V$,
            it holds
            \begin{equation}
                \label{eq:ricci}
                \Ric(V,V)
                =
                \div(\nabla_VV) -
                V\div V
                - \tr((\nabla V)^2).
              \end{equation}
        The covariant derivative of a $(1,1)$-tensor $T$ with respect
        to a vector field $X$ is defined by the formula
        \[
          (\nabla_XT)(Y) = \nabla_X(TY) - T\nabla_XY
          .
        \]
        The divergence of $T$ is the one-form defined by
        \[
          (\div\,T)(v) := \tr(\nabla T)(v)=
            \langle (\nabla_{e_0}T)v,e_0\rangle
            -
            \sum_{i=1}^{n-1}\langle (\nabla_{e_i}T)v,e_i\rangle
            ,
          \]
        where $e_0,e_1,\dots,e_{n-1}$ is any orthonormal basis with
        $e_0$ future-directed.
        Let
        $\delta : = (-1)^k\star^{-1} \de \star$
        denote the codifferential operator on differential $k$-forms, where $\star$ is the Hodge star.
        For a one-form $\omega$ and a two-form $F$, we have $\delta \omega = -\div \omega^\sharp$ and $\delta F = -\div F^\sharp$.

    \subsection{The electromagnetic Lagrangian}\label{sec:Lagrangian}
        Let
        $A \in \Omega^1(M)$
        be a one-form on $M$ and fix $r \in (0,1)$.
        Define the electromagnetic Lagrangian
        $L:TM \to (-\infty,\infty]$ by
        \begin{equation}\label{eq:Ldef}
            L({v}) :=
            \begin{cases}
                - \frac{1}{r} |v|^{r} + \frac{1}{r}-1 -  A(v),
                & \text{$v$ is future-directed or $v=0$,}
                \\
                \infty,
                & \text{otherwise.}
            \end{cases}
        \end{equation}
        We recall, without an explicit computation, the Hamiltonian
        and the Legendre transform associated with $L$; the former is
        \begin{equation}\label{eq:Hformula}
            H(p) =
            \begin{cases}
                \frac{1-r}{r}\left(|p+A|^{-\frac{r}{1-r}}-1\right),
                & \text{$p+A$ is past-directed timelike,}
                \\
                \infty,
                & \text{otherwise,}
            \end{cases}
        \end{equation}
        while the latter is
        \begin{equation}\label{eq:Legendre}
            \cL(p) = -|p+A|^{-\frac{2-r}{1-r}}\,(p+A)^\sharp,
            \qquad
            \cL^{-1}(v) = -|v|^{r-2}v^\flat - A.
        \end{equation}
        We refer the reader to~\cite{Ro70} for more details on
        the Legendre transform.

        Let $F$ be the two-form
        \[
            F : = \de A.
        \]
        
        We denote by $F^\sharp$ the skew-adjoint $(1,1)$-tensor defined by $\langle\,\cdot\,,F^\sharp\,\cdot\,\rangle = F$, i.e.,
        \begin{equation}\label{eq:Fsharp}
            F(X,Y) = \langle X,F^\sharp Y\rangle = -\langle F^\sharp X,Y\rangle
        \end{equation}
        for every pair of vector fields $X,Y$.

        \begin{lemma}\label{lem:lorentzeqlemma}
            A future-directed, timelike $C^1$ curve $\gamma$ solves the Euler{--}Lagrange equation for the
            Lagrangian $L$ if and only if it has constant speed and satisfies
            \begin{equation}
                \label{eq:euler-lagrange-any-speed}
                |\dot\gamma|^{r-2}\nabla_{\dot\gamma}{\dot\gamma}
                =
                F^\sharp \dot\gamma
                .
            \end{equation}
        \end{lemma}

        \begin{proof}
            The proof is a straightforward modification of the proof in the case $A = 0$, which can be found in~\cite{CheegerEbin75}.
        \end{proof}

    \subsection{The Raychaudhuri equation}\label{sec:raychaudhuri}

        Let $u:M \to \RR$ be a solution to the
        \emph{Hamilton{--}Jacobi equation} $H(\de u) = 0$, which by~\eqref{eq:Hformula} reads
        \begin{equation*}\label{HJeq}\tag{HJ}
            |\de u + A| = 1
            \qquad
            \text{ and $\de u + A$ is past-directed.}
        \end{equation*}
        
        Define also $V : =  \cL(\de u)$, where $\cL$ is the Legendre transform; then by~\eqref{eq:Legendre},
        \begin{equation}
            V: = -(\de u + A)^\sharp = -\nabla u - A^\sharp
            ,
        \end{equation}
        and by~\eqref{HJeq}, the vector field $V$ is future-directed and satisfies
        \begin{equation}\label{Valphanueq}
            |V| \equiv 1
            \qquad
            \text{ and }
            \qquad
            \nabla V^\flat
            = -\nabla^2u - \nabla A.
        \end{equation}
        \begin{lemma}\label{lem:VLFE}
            The vector field $V$ solves the \emph{Lorentz force equation}
            \begin{equation*}\label{eq:lorentz}\tag{LFE}
                \nabla_VV = F^\sharp V.
            \end{equation*}
        \end{lemma}
        \begin{proof}
            For every vector field $X$,
            \begin{align*}
                0 & =
                \tfrac12X(|V|^2)
                = \langle \nabla_X V,V\rangle
                = -\nabla^2 u(X,V)
                - (\nabla_X A)(V)
                \\
                \overset{\text{\eqref{eq:facts-differential-geometry}}
                }&{=}
                -\nabla^2 u(X,V)
                - \de A(X,V)
                - (\nabla_V A)(X)
                \\
                &
                =
                \langle \nabla_V V
                , X
                \rangle
                -
                F(X,V)
                = \langle \nabla_VV - F^\sharp V,X\rangle .
                \qedhere
            \end{align*}
        \end{proof}

        Equation~\eqref{eq:facts-differential-geometry} gives also
        \begin{equation}\label{VmunuFmunueq}
            \langle \nabla V^{\flat}, F\rangle
            \overset{\text{\eqref{Valphanueq}}}{=}
            \langle -\nabla^2 u - \nabla A, F\rangle
            =
            -\langle \nabla A,F\rangle
            \overset{\text{\eqref{eq:facts-differential-geometry}}}{=}
            -\tfrac{1}{2}
            \langle F,F\rangle
            .
        \end{equation}

        \begin{proposition}[The Raychaudhuri equation]\label{prop:raychaudhuri}
            The covariant derivative $\nabla V$ decomposes as 
            \begin{equation}\label{eq:kinematic}
                \nabla V
                =
                \sigma + \omega +
                \frac{\theta}{n-1} \left(\Id - V^\flat\otimes V\right)
                +
                V^\flat\otimes F^\sharp V ,
            \end{equation}
            where $\Id$ is the identity,
            \begin{itemize}
                \item the \emph{shear} $\sigma$ is a traceless self-adjoint $(1,1)$-tensor satisfying $\sigma V= 0$,
                \item the \emph{rotation}  $\omega$ is an anti-self-adjoint
                      $(1,1)$-tensor satisfying $\omega V = 0$,
                \item the \emph{expansion} $\theta$ is the divergence of $V$:
                      \[
                        \theta = \div V = \tr(\nabla V)
                        ,
                      \]
            \end{itemize}

            and the Raychaudhuri equation holds:
            \begin{equation*}\label{eq:Rhay}\tag{RE}
                \dot \theta
                =
                -\frac{\theta^2}{n-1} - \langle \sigma,\sigma\rangle
                +
                \langle \omega,\omega\rangle
                - \Ric(V,V) + \div(\nabla_VV)
                ,
            \end{equation*}
            where
            \[\dot \theta = V\div V,\]
            i.e., the dot denotes differentiation by the vector field $V$.
        \end{proposition}
        
        \begin{remark*}
            The decomposition~\eqref{eq:kinematic} is called the \emph{kinematic decomposition} of $\nabla V$.
        \end{remark*}%

        \begin{proof}
            Since $\langle V,V\rangle \equiv 1$, we have $(\nabla V)^\dagger V = \tfrac12\nabla\langle V,V\rangle = 0$, i.e.\ the image of $\nabla V$ is orthogonal to $V$;
            and $\nabla_VV = F^\sharp V$ by~\eqref{eq:lorentz}.
            Thus, subtracting $V^\flat\otimes F^\sharp V$ from $\nabla V$ leaves an endomorphism preserving $V^\perp$, which splits uniquely into its trace part $\tfrac{\theta}{n-1}(\Id - V^\flat\otimes V)$, its traceless self-adjoint part $\sigma$ and its anti-self-adjoint part $\omega$.
            The four terms are pairwise orthogonal with respect to the scalar product~\eqref{eq:scalar-product-definition}, since $\tr\sigma = \tr\omega = 0$, $\sigma V = \omega V = 0$, the shear $\sigma$ is self-adjoint and the rotation $\omega$ is anti-self-adjoint.

            \medskip
            Denote by 
            \[
                P_{V^\perp} := \Id - V^\flat\otimes V
            \]
            the orthogonal projection onto $V^\perp$, and take the trace of the square of~\eqref{eq:kinematic}.
            Since $\sigma$ and $P_{V^\perp}$ are self-adjoint and $\omega$ is anti-self-adjoint, the four squares contribute
            \begin{gather*}
                \tr(\sigma^2) = \langle\sigma,\sigma\rangle,
                \qquad
                \tr(\omega^2) = -\langle\omega,\omega\rangle,
                \\
                \frac{\theta^2}{(n-1)^2}\tr(P_{V^\perp}^2) = \frac{\theta^2}{n-1}
                \qquad\text{and}\qquad
                \tr\bigl((V^\flat\otimes F^\sharp V)^2\bigr) = \langle V,F^\sharp V\rangle^2 = 0,
            \end{gather*}
            and the cross terms vanish since $\tr(XY) = \pm\langle X,Y\rangle$ whenever $X \in \{\sigma,\omega,P_{V^\perp}\}$, and the four terms are pairwise orthogonal.
            Therefore
            \begin{equation}
                \div(\nabla_VV) -
                V\div V
                -
                \Ric(V,V)
                \overset{\text{\eqref{eq:ricci}}}{=}
                \tr((\nabla V)^2)
                =
                \frac{\theta^2}{n-1}
                +
                \langle \sigma,\sigma\rangle
                -
                \langle \omega,\omega\rangle
                .
                \qedhere
            \end{equation}
        \end{proof}

        \begin{lemma}\label{lem:omega}
            The rotation $\omega$ satisfies
            \begin{equation}\label{eq:omegasquared}
                2\langle \omega,\omega\rangle = \tfrac12\langle F,F\rangle + F^2(V,V).
            \end{equation}
        \end{lemma}

        \begin{proof}
          It holds that
            \[
              \nabla V^\flat
              \overset{\text{\eqref{Valphanueq}}}{=}
              -\nabla^2 u
              -\nabla A
              =
              -\nabla^2 u
              -\nabla A
              +
              \frac{F}{2}
              -
              \frac{F}{2}
              ,
            \]
            therefore, by~\eqref{eq:facts-differential-geometry}, the
            anti-symmetric part of $\nabla V^\flat$ is
            $-\frac{1}{2} F$, and since $(\nabla V^\flat)^\sharp = (\nabla V)^\dagger$ by~\eqref{eq:Fsharp}, the anti-self-adjoint part of
            $\nabla V$ is $\tfrac12F^\sharp$,
            so by the definition of $\omega$,
            \begin{equation}\label{eq:2omega}
                2\omega
                =
                P_{V^\perp}
                (\nabla V - (\nabla V)^\dagger)
                P_{V^\perp}
                =
                P_{V^\perp}F^\sharp P_{V^\perp}.
            \end{equation}

            It follows that
            \begin{equation*}
                \begin{aligned}
                    2\langle \omega,\omega\rangle
                    \overset{\text{\eqref{eq:2omega}}
                    }&{=}
                    \tfrac{1}{2}
                    \tr
                    \left(
                    P_{V^\perp}F^\sharp P_{V^\perp}P_{V^\perp}(F^\sharp)^\dagger P_{V^\perp}
                    \right)
                    =
                    -\tfrac{1}{2}
                    \tr
                    \left(
                    \left(F^\sharp \left(\Id - V^\flat \otimes V\right)\right)^2
                    \right)
                    \\
                    & =
                    -\tfrac{1}{2}
                    \tr
                    \left(
                    \left(
                        F^\sharp - V^\flat \otimes F^\sharp V
                        \right)^2
                    \right)
                    =
                    -\tfrac{1}{2}
                    \tr((F^\sharp)^2)
                    +
                    \tr(V^\flat \otimes (F^\sharp)^2V)
                    \\
                    &
                    =
                    \tfrac{1}{2}
                    \langle F,F\rangle
                    +
                        F^2(V,V)
                    ,
                \end{aligned}
            \end{equation*}
            where in the third equality we used $\tr\bigl((V^\flat\otimes F^\sharp V)^2\bigr) = \langle V,F^\sharp V\rangle^2 = 0$ and
            $\tr\bigl(F^\sharp(V^\flat\otimes F^\sharp V)\bigr) = \tr\bigl((V^\flat\otimes F^\sharp V)F^\sharp\bigr) = \langle V,(F^\sharp)^2V\rangle$.
        \end{proof}

    \subsection{Electromagnetic Bochner inequality}\label{sec:bochner}

        Denote by $SM \subseteq TM$ the set of future-directed unit tangent vectors:
        \[
            SM : = \{v \in TM: \langle v,v\rangle  = 1\,\,\text{ and } \,\, v \text{ is future-directed}\}.
        \]

        \begin{definition}\label{def:electromagnetic-ricci-curvature}
            The \emph{electromagnetic Ricci curvature} is the function
            $\Ric_F: SM\to \RR$ given by
            \begin{equation}\label{eq:Kadef}
                \Ric_F := \Ric + \delta F + \tfrac14\langle F,F\rangle - \tfrac12F^2,
            \end{equation}
            where $F^2 : =(F^\sharp F^\sharp)^\flat$ is a
            $(2,0)$-tensor, i.e.,
            \[
                F^2(X,Y) = \langle F^\sharp F^\sharp X,Y\rangle  = -\langle F^\sharp X,F^\sharp Y\rangle  = -F(F^\sharp X,Y)
            \]
            for every pair of vector fields $X,Y$.
        \end{definition}
        \begin{remark}
            We view all four terms in the definition of $\Ric_F$ as functions on $SM$, so that adding them makes sense:
            the first and the last, $\Ric$ and $-\tfrac12F^2$, are quadratic in $v$;
            the second, $\delta F$, is linear; and the third depends only on the basepoint of $v$.
            When the field is source-free (i.e.\ when $\delta F = 0$), $\Ric_F$ is a $(2,0)$-tensor (if we extend the term $\tfrac14 \langle F,F\rangle $ to $\tfrac14 \langle F,F\rangle  \cdot g$).
        \end{remark}

        \begin{remark}\label{rem:physical-Ricci}
            \emph{Physical interpretation of $\Ric_F$.}
            Suppose that $n = 4$ and that $M$ is oriented.
            The vector fields
            \begin{equation}\label{eq:elemagV}
                \bE_V := F^\sharp V \qquad \text{and} \qquad \bB_V := (\star F)^\sharp V
            \end{equation}
            are the \emph{electric} and \emph{magnetic} fields measured in the reference frame $V$, respectively.
            Both are spacelike.
            The function
            \[
                \rho_V : = -\delta F(V)
            \]
            is the \emph{charge density} measured in the reference frame $V$.
            With this notation,
            \[
                \Ric_F(V) = \Ric(V,V) - \rho_V + \frac12|\bB_V|^2 - |\bE_V|^2.
            \]
        \end{remark}

        \begin{remark}\label{rem:Kaluza-Ricci}
            \emph{$\Ric_F$ as Ricci curvature.}
            Let $\tilde M := M \times S^1$.
            The metric
            \[
                \tilde g = g - (\de\vphi - A)^2,
            \]
            on $\tilde M$, where $\vphi$ denotes the $S^1$ coordinate, is (a special case of) the \emph{Kaluza{--}Klein metric}.
            If $\gamma$ is a unit-speed solution to the Lorentz force equation and $\phi$ is a solution to $\dot\phi -  A(\dot\gamma) = 1$, then the curve $\tilde\gamma : = (\gamma,\phi)$ on $\tilde M$ is a null geodesic of the metric $\tilde g$,
            and conversely, if $\tilde \gamma = (\gamma,\phi)$ is a null geodesic on $\tilde M$ whose projection $\gamma$ to $M$ is timelike and satisfies $\dot\phi - A(\dot\gamma) > 0$, then the unit-speed reparametrization of $\gamma$ is a solution to the Lorentz force equation, see e.g.~\cite{Minguzzi03}.
            There is a simple relation between $\Ric_F$ and the Ricci curvature $\Ric_{\tilde g}$ of the Kaluza{--}Klein metric $\tilde g$: for every $v \in SM$,
            \[
                \Ric_F(v) = \Ric_{\tilde g} (\tilde v, \tilde v), \qquad \text{where} \qquad \tilde v : =v + (1 + A(v))\partial_\vphi,
            \]
            as follows from the formulas in~\cite[Sec.~XIV.2]{ChoquetBruhat09}. Since we work with slightly different notations and sign conventions, we provide a self-contained computation in Appendix~\ref{app:KK}.
        \end{remark}

        \begin{remark}\label{rem:RandersRicci}
            \emph{Comparison with Lorentz{--}Finsler structures.}
            Unit-speed minimizers of the
            parametrization-invariant functional $\int
            -|\dot\gamma| - A(\dot\gamma)$, whose integrand is
            positively $1$-homogeneous on the future causal cone,
            are solutions to the Lorentz force equation~\eqref{eq:lorentz}
            (see Lemma~\ref{lem:paramfunctional}).
            Such functionals were studied by Randers~\cite{Randers41}
            in an early attempt to unify general relativity and electromagnetism.
            Finsler metrics of the form $|v|_g +
            A(v)$ where $g$ is a Riemannian metric and $|A|_g < 1$ are therefore called \emph{Randers metrics}.
            However, unless $A \equiv 0$, the function
            $-\tfrac12\left(|v| + A(v)\right)^2$ on the future causal
            cone is \emph{not} a Lorentz{--}Finsler structure in the sense of
            Lu{--}Minguzzi{--}Ohta~\cite{LuMinguzziOhta21}, so that the
            theory developed there does not apply to our Lagrangian.
            Indeed, a Lorentz{--}Finsler structure is negative on its
            future timelike cone and extends continuously by zero to
            its light cone.
            The function $-\tfrac12\left(|v| + A(v)\right)^2$ is
            continuous on the whole future causal cone, and its value
            at a future-directed null vector $v$ is $-\tfrac12 A(v)^2$.
            Hence, if it were a Lorentz{--}Finsler structure, then $A$
            would vanish on all future-directed null vectors,
            forcing $A \equiv 0$.
            In particular, $\Ric_F$ is not a special case of the
            weighted Ricci curvature introduced in~\cite{LuMinguzziOhta21}.
        \end{remark}

        \begin{remark}\label{rem:Riemannian-Ricci}
            \emph{The Riemannian case.}
            For the analogue of $\Ric_F$ for $g$ Riemannian, which has the same form as the one above, see~\cite{Assouline26} and references therein.
            In the Riemannian case, the quantity $\Ric_F$ is a special case of a Ricci curvature for Tonelli Lagrangians, see~\cite[Section 7.1]{Assouline24}.
        \end{remark}

        With the definition of $\Ric_F$ in place, we can formulate the following
        Bochner-type inequality.
        \begin{proposition}[Electromagnetic Bochner inequality]\label{prop:Bochner}
            Let $(M,g)$ be a time-oriented Lorentzian manifold, let $A$ be a one-form on $M$  and let $F = \de A$.
            Let $u:M\to \RR$ be a smooth solution to the Hamilton{--}Jacobi equation~\eqref{HJeq}, i.e.
            \[
                \langle V,V\rangle  = 1,
                \qquad \text{ where } \qquad
                V =  -\nabla u - A^\sharp.
            \]

            Then
            \begin{equation}\label{eq:Bochner}
                V\div V +  \frac{(\div V)^2}{n-1} + \Ric_F(V)\le 0.
            \end{equation}

            Moreover, for every $x \in M$, every past-directed unit covector $p \in T^*_xM$ and every $c \in \RR$ there exists a neighborhood $U \ni x$ and a smooth solution $u:U \to \RR$ to~\eqref{HJeq} such that
            \[
                \de u\vert_x =  p - A\vert_x, \quad (\div V)(x) = c, \quad \text{ and equality holds in~\eqref{eq:Bochner} at the point $x$}
            \]
            where $V := -\nabla u - A^\sharp$.
        \end{proposition}

        \begin{proof}
            Since $\sigma$ annihilates the timelike vector $V$, its norm is nonnegative:
            \begin{equation}
              \label{eq:sheer-positive}
              \langle \sigma,\sigma\rangle  \ge 0,
            \end{equation}
            and vanishes if and only if $\sigma = 0$.
            Moreover, the vector field $V$ satisfies
            \begin{equation}
              \label{eq:divergence-nabla-v-v}
              \begin{aligned}
                \div(\nabla_VV)
                \overset{\text{\eqref{eq:lorentz}}
                }&{=}
                   \div(F^\sharp V)
                   =
                   (\div F^\sharp)(V) +
                   \tr(F^\sharp\nabla V)
                \\
                \overset{\text{\eqref{eq:scalar-product-definition}}}
                 &{=}
                   -\delta F(V)
                   +
                   \langle F, \nabla V^\flat\rangle
                   \overset{\text{\eqref{VmunuFmunueq}}}{=}
                   -\delta F(V)
                   -
                   \frac{1}{2}
                   \langle F,F\rangle
                   .
              \end{aligned}
            \end{equation}
            Hence, it holds that
            \begin{align*}
              0
              \overset{\text{\eqref{eq:sheer-positive}}}
              &\geq
                -\langle
                \sigma,\sigma
                \rangle
                \overset{\text{\eqref{eq:Rhay}}}
                =
                \dot\theta + \frac{\theta^2}{n-1}
                +\Ric(V,V)
                - \div(\nabla_VV)
                -
                \langle \omega,\omega\rangle
              \\
              \overset{\text{\eqref{eq:divergence-nabla-v-v}}}
                &=
                \dot\theta + \frac{\theta^2}{n-1}
                +\Ric(V,V)
                +\delta F(V)
                +\tfrac{1}{2}
                \langle F, F\rangle
                -
                \langle \omega,\omega\rangle
                \\
                \overset{\text{\eqref{eq:omegasquared}}
                }&{=}
                \dot\theta + \frac{\theta^2}{n-1}
                +\Ric(V,V)
                +\delta F(V)
                +\tfrac{1}{4}
                \langle F, F\rangle
                -
                \tfrac12 F^2(V,V)
                ,
            \end{align*}
            with equality if and only if $\sigma = 0$.
            The conclusion follows by recalling the definitions of
            $\theta$ and $\dot\theta$.

            \medskip
            For the ``moreover'' part, let $S$ be a hypersurface
            through $x$ whose tangent space $T_xS$ is the kernel of $p$ and whose second fundamental form vanishes at
            $x$.
            Let $\varphi : S \to \RR$ be a smooth function with
            $\de\varphi\vert_x = (p - A\vert_x)\vert_{T_xS}$.
            By~\eqref{eq:Legendre}, the fiber derivative of $H$ at $p - A\vert_x$ is $\cL(p - A\vert_x) = -p^\sharp$, which is not tangent to $S$.
            Hence, after shrinking $S$, the implicit function theorem yields a section $\theta$ of $T^*M\vert_S$ with $\theta(x) = p - A\vert_x$, $\theta\vert_{TS} = \de\varphi$ and $H\circ\theta = 0$, so that the Cauchy problem $H(\de u) = 0$, $u\vert_S = \varphi$ is noncharacteristic, hence admits a smooth
            solution $u$ defined near $x$ (see e.g.~\cite[Th.~22.35]{Lee13}), which is a solution
            of~\eqref{HJeq}.
            Since $\de u\vert_x + A\vert_x$ is a past-directed unit covector and
            \[
                (\de u + A)\vert_{T_xS} = p\vert_{T_xS} = 0,
            \]
            we have $\de u\vert_x = p - A\vert_x$.
            Differentiating~\eqref{HJeq} gives
            $\nabla^2u(X,V) = -(\nabla_XA)(V)$, and on the orthogonal
            complement of $V\vert_x$ the symmetric part of $\nabla V$
            is
            $-\Hess\varphi\vert_x - \frac{1}{2}(\nabla A +(\nabla
            A)^\transp)\vert_x$.
            Choosing $\varphi$ so that
            $\Hess\varphi\vert_x = - \frac{1}{2}(\nabla A +(\nabla
            A)^\transp)\vert_x - \tfrac{c}{n-1}\,g$ gives
            $\sigma(x)=0$ and $(\div V)(x) = c$.
            Finally, $\sigma(x)=0$ implies that Bochner's inequality is
            saturated.
        \end{proof}

        \begin{remark}\label{rem:Bochner-BoxA}
            \emph{The Bochner inequality in terms of $\Box^A$.}
            If we denote $\nabla^A u : = \nabla u + A^\sharp$ and $\Box^A u : = \div(\nabla^A u) = \Box u + \div A^\sharp$,
            where $\Box = \div\nabla$ is the d'Alembertian, then $\nabla^Au = -V$ and $\Box^Au = -\div V$, so that the Bochner inequality~\eqref{eq:Bochner} takes the more familiar form
            \[
                \langle \nabla\Box^Au,\nabla^Au \rangle +  \frac{(\Box^Au)^2}{n-1} + \Ric_F(-\nabla^Au)\le 0.
            \]
            If we assume the \emph{Lorenz gauge condition} $\delta A = 0$, which is always possible locally (and also globally when $M$ is globally hyperbolic~\cite[Theorem 3.2.11]{BaerGinouxPfaeffle07}), then $\Box^A = \Box$.
        \end{remark}
        \subsection{Charge-to-mass ratio, Einstein's equations, and unboundedness of \texorpdfstring{$\Ric_F$}{RicF}}
            The Lorentz force equation~\eqref{eq:lorentz} describes the motion of a particle of unit charge-to-mass ratio in the field $F$.
            One can consider arbitrary charge-to-mass ratios by setting
            \[
                F = s \, \trueEMfield,
            \]
            where $s$ is the charge-to-mass
            ratio of the test particle and $\trueEMfield$ is the
            electromagnetic field, both expressed in Heaviside{--}Lorentz
            units with the speed of light set to one.
            Note that $F$ still describes the equations of motion via~\eqref{eq:lorentz}.
            The distinction between $F$ and $\trueEMfield$ allows one to
            couple the Einstein field equation to Maxwell's
            equations, as we will now explain.

              With our signature convention,
              the \emph{electromagnetic stress-energy tensor} is the
              $(2,0)$-tensor
            \begin{equation}\label{EMSEeq}
              T^{\mathrm{em}} =
              \trueEMfield^2
              +
              \tfrac{1}{4}\langle \trueEMfield,\trueEMfield\rangle
              \,
              g
              .
            \end{equation}
            
            The \emph{Einstein field equation} coupled to the
            source-free electromagnetic field $\trueEMfield$ is
            \begin{equation*}\label{EMeq}\tag{EE}
                \Ric - \tfrac12 \Scal g - \Lambda \, g= \kappa\, T^{\mathrm{em}},
            \end{equation*}
            where $\Scal$ is the scalar curvature, $\kappa = 8\pi G$ is the
            \emph{Einstein gravitational constant}, $G$ being Newton's gravitational constant, and $\Lambda$ is
            the \emph{cosmological constant} (the minus sign in front of $\Lambda$
            is due to our signature convention $(+ - \cdots -)$).
            Equation~\eqref{EMeq} and the source-free Maxwell equations $\de \trueEMfield = 0$ and $\delta \trueEMfield = 0$ are together called the \emph{Einstein{--}Maxwell equations}.
            Substituting~\eqref{EMSEeq} into~\eqref{EMeq} gives
            \begin{equation}\label{Req}
              \Ric =
              \Big(
              \tfrac{1}{2}
              \Scal
              +\Lambda
              +\tfrac{1}{4}
              \kappa\, \langle
              \trueEMfield,\trueEMfield\rangle
              \Big)
              \, g
              +
              \kappa\,  \trueEMfield^2
              ,
            \end{equation}
            which for $n\ge 3$ is equivalent to
            \[
              \Ric = \kappa\Big(\trueEMfield^2 + \frac{\langle\trueEMfield,\trueEMfield\rangle}{2(n-2)}\, g\Big) - \frac{2\Lambda}{n-2}\, g.
            \]
            
            Hence, if $n \ge 3$ and the Einstein{--}Maxwell equations hold, then the
            electromagnetic Ricci curvature corresponding to a particle with
            charge-to-mass ratio $s$ is 
            \begin{equation}\label{eq:RicFswithEM}
              \Ric_F =
              \bigg(
              \kappa
              -
              \frac{s^2}{2}
              \bigg)
              \trueEMfield^2
              +
              \bigg(
              \frac{\kappa}{2(n-2)}
              +
              \frac{s^2}{4}
              \bigg)
              \langle\trueEMfield,\trueEMfield\rangle\, g
              -
              \frac{2\Lambda}{n-2}\, g.
            \end{equation}

        \begin{lemma}\label{lem:not-NEC-implies-not-SEC}
          Let $n \ge 3$ and let $F \ne 0$ be a skew-symmetric bilinear form on Minkowski space $\RR^{1,n-1}$.
          Let $F^2(u,w) := \langle F^\sharp F^\sharp u, w\rangle$.
          Then $F^2(v,v) > 0$ for some null vector $v$.
          In particular, $\sup_{\langle w,w \rangle=1}F^2(w,w) = +\infty$.
        \end{lemma}
        \begin{proof}
          Not every null vector is an eigenvector of $F^\sharp$.
          Indeed, otherwise we could write $F^\sharp v = \lambda(v) v$
          for every null vector $v$,
          where $\lambda$ is an even, continuous function of $v$
          with values in the finite set of real eigenvalues of $F^\sharp$,
          as can be seen by writing $\lambda(v) = \langle F^\sharp v,z\rangle/\langle v,z\rangle$
          for some fixed timelike vector $z$.
          Since $n \ge 3$, the set of future-directed null vectors is connected, and therefore $\lambda$ is constant on the set of null vectors.
          Since null vectors span $\RR^{1,n-1}$, it follows that $F^\sharp = \lambda\,\mathrm{id}$, and skew-adjointness forces $\lambda = 0$, i.e.\ $F = 0$, a contradiction.

          \medskip
          Let $v$ be a null vector which is not an eigenvector of $F^\sharp$.
          Then by skew-symmetry, $F^\sharp v$ lies in the orthogonal complement of $v$ but not in the line spanned by $v$.
          The orthogonal complement of $v$ contains no timelike vectors, and its only null vectors are multiples of $v$, so $F^\sharp v$ is spacelike.
          Since $F$ is skew-symmetric, $F^2(v,v) = -\langle F^\sharp v,F^\sharp v\rangle > 0$.

          \medskip
          Let $u$ be a null vector with $\langle u,v\rangle = 1/2$, and for $a > 0$ let $w_a := a^{-1}u + av$.
          Then $\langle w_a,w_a\rangle = 1$ and, since $F^2$ is symmetric,
          \[
            F^2(w_a,w_a) = a^{-2}F^2(u,u) + 2\,F^2(u,v) + a^2F^2(v,v) \longrightarrow +\infty \qquad \text{as } a \to \infty. \qedhere
          \]
        \end{proof}

        \begin{remark}\label{rem:RicFunbounded}
          A consequence of the previous lemma and
          Equation~\eqref{eq:RicFswithEM} is that if $n \ge 3$, the
          electromagnetic field does not vanish, and the charge-to-mass ratio $s$
          of the test particles satisfies
          $|s| > \sqrt{2\,\kappa}$, then $\Ric_F$
          is not bounded from below on $SM$.
          In SI units, this inequality reads $|s| > 4\sqrt{\pi G
            \vacuumper}$.
          This is the case for protons and electrons: in SI units,
          \begin{equation*}
            4
            \sqrt{ \pi G \vacuumper}
            \approx
            1.72\times 10^{-10}
            \,  \mathrm{C}\,\mathrm{kg}^{-1}
            <
            \frac{\elementarycharge}{m_{p}}
            \approx
            9.58\times 10^7
            \,  \mathrm{C}\,\mathrm{kg}^{-1}
            <
            \frac{\elementarycharge}{m_{e}}
            \approx
            1.76\times 10^{11}
            \,  \mathrm{C}\,\mathrm{kg}^{-1}
            ,
          \end{equation*}
          where $\vacuumper$ is the vacuum permittivity,  $\elementarycharge$ is the elementary charge, and $m_p$ and $m_e$ are the masses of the proton and the electron, respectively.

          \medskip
          Moreover, since negativity of $(\kappa - s^2/2)\trueEMfield^2$ on some null vector is an open condition, 
          $\Ric_F$ remains unbounded from below in the
          presence of a source with small stress-energy tensor $T$.
          Indeed, by~\eqref{EMeq} this adds the term $\kappa T$ to the quadratic part of $\Ric_F$, while the other two terms are fiberwise constant and linear, and hence cannot prevent unboundedness.

          \medskip
          For this reason we impose lower bounds on $\Ric_F$
          only on specific regions of $SM$.
        \end{remark}

    \subsection{Weighted manifolds}\label{sec:weighted}

        We now state Theorem~\ref{thm:DC} for a general
        reference measure.
        The reader interested only in the unweighted case may skip this
        subsection and take $\mm = \Vol_g$, i.e.\ $\psi \equiv 0$, throughout;
        all weighted quantities then reduce to their unweighted
        counterparts.

        \medskip
        Given a measure $\mm = e^{-\psi}\Vol_g$ on $M$, where $\psi : M \to \RR$ is a smooth function, the divergence of a vector field $X$ with respect to $\mm$ is defined by
        \begin{equation}
          \label{eq:weighted-divergence}
          \div_\mm X = \div X - \de\psi(X),
        \end{equation}
        and the weighted codifferential $\delta_\mm$ of the electromagnetic field $F$ with respect to $\mm$ is
        \begin{equation}
          \label{eq:weighted-codifferential}
          \delta_\mm F = \delta F + \iota_{\nabla \psi}F,
        \end{equation}
        where $\iota$ is the interior product, i.e. $(\iota_{X}F)Y = F(X,Y)$.
        Recall that the weighted Ricci curvature
        $\Ric_\mm$, also known as Bakry{--}\'Emery curvature tensor,
        is defined by
        \begin{equation}
          \label{eq:weighted-ricci}
          \Ric_\mm = \Ric + \Hess\psi.
        \end{equation}
         
        We define accordingly
        \begin{equation}\label{eq:RicFmdef}
          \Ric_{F,\mm}
          :=
          \Ric_\mm + \delta_\mm F +
          \tfrac14 \langle F,F\rangle
          - \tfrac12F^2
          =
          \Ric_F
          +
          \Hess \psi
          +
          \iota_{\nabla\psi} F
          .
        \end{equation}
        \begin{proposition}[Weighted electromagnetic Bochner inequality]\label{prop:WeightedBochner}
            Let $(M,g)$ be a time-oriented Lorentzian manifold, let $\mm = e^{-\psi}\Vol_g$ be a measure on $M$ with a smooth density, let $A$ be a one-form on $M$ and let $F = \de A$.
            Let $U\subseteq M$ be an open set and let $u:U\to \RR$ be a smooth solution to the Hamilton{--}Jacobi equation~\eqref{HJeq}, i.e.
            \[
                |V| = 1,
                \qquad \text{ where } \qquad
                V =  -\nabla u - A^\sharp.
            \]
            Then
            \begin{equation}\label{eq:WeightedBochner}
                V\div_\mm V + \Ric_{F,\mm}(V)\le 0.
            \end{equation}
            For every $x \in M$ and every past-directed unit covector $p \in T^*_xM$, there exists a neighborhood $U \ni x$ and a smooth solution $u:U \to \RR$ to~\eqref{HJeq} such that $\de u\vert_x =  p - A\vert_x$ and equality holds in~\eqref{eq:WeightedBochner}.
        \end{proposition}

        \begin{proof}
          We have
            \begin{align*}
              V\div_\mm V
              \overset{\text{\eqref{eq:weighted-divergence}}}
              &
                = V\div V - V( V(\psi))
                = V\div V
                - \Hess \psi(V,V)
                - \langle \nabla\psi,\nabla_VV\rangle
              \\
              \overset{\text{\eqref{eq:lorentz}}}
              &
                =
                V \div V
                - \Hess\psi(V,V)
                - \langle \nabla\psi,F^\sharp V\rangle
                =
                V\div V
                - \Hess\psi(V,V)
                - (\iota_{\nabla\psi}F)(V)
              \\
              \overset{\text{\eqref{eq:Bochner}}}
              &
                \leq
                -
                \Ric_{F}(V)
                -\frac{(\div V)^2}{n-1}
                - \Hess\psi(V,V)
                - (\iota_{\nabla\psi}F)(V)
              \\
              &
                \leq
                -
                \Ric_{F}(V)
                - \Hess\psi(V,V)
                - (\iota_{\nabla\psi}F)(V)
                \overset{\text{\eqref{eq:RicFmdef}}}
                =
                -\Ric_{F,\mm}(V)
                .
            \end{align*}
            
            The equality clause in Proposition~\ref{prop:Bochner} implies that we can always find a local smooth solution $u$ to the Hamilton{--}Jacobi equation with prescribed differential at a point $x \in M$ such that $(\div V)(x) = 0$, and then equality holds at $x$ in~\eqref{eq:Bochner} and therefore also in~\eqref{eq:WeightedBochner}.
        \end{proof}

        \begin{remark*}
          Unlike the unweighted Bochner inequality~\eqref{eq:Bochner},
          the weighted inequality~\eqref{eq:WeightedBochner} involves neither the dimension $n$ nor
          an effective dimension $N \ge n$.
          One can define an $N$-dimensional Bakry{--}\'Emery curvature
          tensor and state a corresponding weighted Bochner inequality,
          but for simplicity we do not consider this setting.
        \end{remark*}

\section{Electromagnetic displacement convexity}\label{sec:dc}

    \subsection{Optimal transport and displacement interpolations}

        Let $(M,g)$ and $A$ be as in the previous section.
        Hereinafter, unless stated differently, we assume in addition
        that $(M,g)$ is \emph{globally hyperbolic}, i.e., $(M,g)$ is strongly causal and every causal diamond in $M$ is compact, see e.g.~\cite[p.~411]{ONeill83}.
        We denote by $\I\subset M\times M$ the chronological relation
        and we shall write $x_0\ll x_1$ if $(x_0,x_1)\in \I$.
        Let $L$ be the electromagnetic Lagrangian defined in~\eqref{eq:Ldef}.
        For a piecewise-$C^1$ curve $\gamma:[0,\ell]\to M$, we define the \emph{action} of $\gamma$ by
        \[
            \rS[\gamma] : = \int_0^\ell L(\dot\gamma(t))\,\de t \in (-\infty,\infty],
        \]
        and define a cost function $\cc$ on $M\times M$ by
        \begin{equation}\label{eq:cdef}
            \cc(x,y) : = \inf_\gamma \rS[\gamma],
        \end{equation}
        where the infimum is taken over all piecewise-$C^1$ chronological curves
        $\gamma$ joining $x$ to $y$,
        with the convention $\inf\varnothing=+\infty$.
        A curve $\gamma$ attaining the infimum in~\eqref{eq:cdef} is called a \emph{minimizing extremal}.
        See, e.g.,~\cite{AssoulineManini} or~\cite{Assouline24} for more details.

        \medskip
        We record without proof the following lemma,
        which is a straightforward consequence of the fact that $\xi-\xi^r/r \ge 1 - 1/r$ for all $\xi > 0$, with equality precisely at $\xi=1$, together with parametrization invariance of the functional~\eqref{eq:param-inv-func}.

        \begin{lemma}\label{lem:paramfunctional}
            A piecewise-$C^1$ future-directed timelike curve $\gamma$ is a minimizing extremal if and only if $\gamma$ has unit speed and
            minimizes the functional
            \begin{equation}\label{eq:param-inv-func}
              \gamma\mapsto
              \int_\gamma
              \bigl[-|\dot\gamma(\tau)|-A(\dot\gamma(\tau))
              \bigr]\,\de \tau
              =
              -
              \Len(\gamma)
              -
              \int_\gamma
              A(\dot\gamma(\tau))
              \,\de \tau
            \end{equation}
            among all piecewise-$C^1$ future-directed timelike curves with the same endpoints as $\gamma$.
        \end{lemma}

        Thus, although the Lagrangian $L$ contains the term $|v|^r$, the cost $\cc$ corresponds to the cost $\ell_1$, rather than $\ell_r$, in Lorentzian optimal transport~\cite{CavallettiMondino24,BraunMcCann24,Suhr18}.

        \medskip
        We recall a few facts from optimal transport theory, with a
        particular emphasis on the Lorentzian case.
        The reader may refer to the monograph~\cite{Villani09} 
        for a general exposition of optimal transport theory,
        to~\cite{CavallettiMondino22a}
        for a review
        on Lorentzian optimal transport, and
        to~\cite{BernardBuffoni,BernardBuffoni06,Assouline24} for optimal transport for Tonelli
        Lagrangians.
        
        \medskip

        Denote by $\Prob_{\text{ac}}(M)$ the set of absolutely
        continuous Borel probability measures on $M$,
        and set
        \[
            \sP_\ll:=
            \{
            (\mu_0,\mu_1)
            \in
            \Prob_{\text{ac}}(M)
            \times
            \Prob_{\text{ac}}(M)
            \colon
            \supp \mu_0\times\supp\mu_1\Subset \I
            \}
            .
        \]
        
        In the terminology of
        Cavalletti{--}Mondino~\cite[Definition~2.27 and Corollary~2.29]{CavallettiMondino24},
        every pair $(\mu_0,\mu_1) \in \sP_\ll$ is strongly
        timelike $p$-dualizable for every $p\in(0,1)$.
        It has been proven~\cite[Lemma~4.4, Theorems~4.3 and~5.8, and Corollary~5.9]{McCann20} that, for pairs of measures
        $(\mu_0,\mu_1)\in \sP_{\ll}$, the optimal transport cost
        problem with cost (a power of) the time separation enjoys
        Kantorovich duality, admits transport \emph{maps}, and
        gives rise to displacement interpolations.
        In the electromagnetic setting, we need to require
        slightly more.
        As was shown by Minguzzi and S\'anchez~\cite{MinguzziSanchez06},
        minimizers of the functional~\eqref{eq:param-inv-func}
        may be null geodesics, even if their endpoints are chronologically related.
        We rule out this possibility by postulating the absence of action-minimizing null
        curves joining the supports of the measures $\mu_0$ and $\mu_1$.

        \medskip
        Set
        \begin{equation}
          \label{eq:I-A-definition}
          \I_A : =
          \bigg\{
          (x_0,x_1) \in \I \,\colon
          \inf_{\gamma}
          -
          \int_\gamma A(\dot\gamma(\tau))
          \,\de\tau
          > \cc(x_0,x_1)
          \bigg\}
          ,
        \end{equation}
        where the infimum is over null geodesics $\gamma$ joining
        $x_0$ to $x_1$, with $\inf\varnothing := +\infty$.
        In light of Lemma~\ref{lem:paramfunctional}, minimizing
        extremals joining a pair $(x_0,x_1)\in\I_A$ are not null
        {(pre-)}geodesics.
        We set
        \[
            \sP_A : = \{(\mu_0,\mu_1)\in\sP_\ll \,\colon\, \supp\mu_0\times\supp\mu_1 \Subset \I_A\}.
        \]
        
        If $(\mu_0,\mu_1) \in \sP_A$ then no null geodesic joining a point of $\supp\mu_0$ to a point of $\supp\mu_1$ is action-minimizing.
        When no pair $x_0 \ll x_1$ is joined by a null geodesic at all,
        $\sP_A = \sP_\ll$.
        This is the case in Minkowski spacetime.
        More generally, if $M$ is strongly causal, then there exists an open set $U \subseteq M\times M$ containing the diagonal such that $\I_A\cap U = \I\cap U$ for every one-form $A$, see~\cite[Rem.~6.1]{AssoulineManini}.
        In general, every pair in $\sP_\ll$ lies in $\sP_{sA}$ for all sufficiently small charge-to-mass ratios $s$.
        \begin{proposition}[{\cite[Lem.~6.4]{AssoulineManini}}]\label{prop:smalls}
            Let $(\mu_0,\mu_1) \in \sP_\ll$. There exists $s_1 > 0$
            such that for every $s \in (-s_1,s_1)$, we have that
            $(\mu_0,\mu_1)\in \sP_{sA}$.
        \end{proposition}

        \medskip
        An \emph{optimal coupling} is a measure $\coupling$ on $M \times M$ minimizing
        \[
            \int_{M\times M} \cc(x_0,x_1)\,\de\coupling(x_0,x_1)
        \]
        among all couplings between $\mu_0$ and $\mu_1$, i.e. Borel probability measures on $M\times M$ whose first and second marginals are $\mu_0$ and $\mu_1$, respectively.
        A Borel map $\rT : M \to M$ with $\rT_\sharp\mu_0 = \mu_1$ is called an \emph{optimal transport map} from $\mu_0$ to $\mu_1$ if the coupling $(\id,\rT)_\sharp\mu_0$ is optimal.

        \medskip
        Denote by $\Phi : SM \times {[}0,\infty) \to SM$ the flow map
        of the Lorentz-force equation~\eqref{eq:lorentz}, so
        that $\Phi(v,\tau) = \dot\gamma_v(\tau)$ where $\gamma_v$ is
        the solution to~\eqref{eq:lorentz} with initial velocity
        $v$. Denote by $\mmz$ the subset of
        $SM\times{[}0,\infty)$ consisting of pairs $(v,\ell)$ for which
        the curve $\gamma_v(\tau) = \pi\left(\Phi(v,\tau)\right)$ is
        action-minimizing on ${[}0,\ell]$, i.e.
        \[
            \mmz : =
            \left\{
            (v,\ell) \in SM \times {[}0,\infty)
            \,\, \colon \, \,
            \cc\left(\gamma_v(0),\gamma_v(\ell)\right)
            =
            \rS\left[\gamma_v\vert_{[0,\ell]}\right]
            \right\}
        \]
        where $\pi:SM \to M$ is the natural projection.
        Note that elements of $\mmz$ are in one-to-one correspondence with timelike action-minimizing curves defined on intervals of the form $[0,\ell]$ for $\ell > 0$.

        \begin{definition}[Initial transport measures]\label{def:initial}
            Let $\cX_0\subseteq M$ be a Borel set and let $\mu_0$ be a Borel measure on $\cX_0$.
            An \emph{initial transport measure} for $\mu_0$ is a measure on $\mmz$ of the form
            \[
                \tilde \mu_0  : = (V_0,\ell)_\sharp\mu_0
            \]
            where
            \[
                (V_0,\ell):\cX_0 \to \mmz
            \]
            is a Borel function such that $V_0:\cX_0 \to SM$ is a vector field, i.e. $\pi\circ V_0 = \id$.
            The initial transport measure $\tilde\mu_0$ is called \emph{monotone} if for all $x,y \in \cX_0$ and all $\tau \ge 0$,
            \[
                \Phi(V_0\vert_x,\tau) = V_0\vert_y
                \qquad \implies \qquad
                \ell(x) \le \ell(y) + \tau.
            \]
        \end{definition}

        Monotonicity means that the initial transport measure respects the order of points along each trajectory of the flow $\Phi$:
        if a solution to~\eqref{eq:lorentz} issuing from $x$ at velocity $V_0\vert_x$ passes through $y$ after time $\tau$,
        then it must terminate no later than the trajectory issuing from $y$ at velocity $V_0\vert_y$.

        \begin{definition}[Displacement interpolations]\label{def:di}
            A family $(\mu_\lambda)_{0 \le \lambda \le 1}$ of Borel probability measures on $M$ with $(\mu_0,\mu_1) \in \sP_A$ is called a \emph{displacement interpolation} if there exists an initial transport measure $\tilde\mu_0 = (V_0,\ell)_\sharp\mu_0$ for $\mu_0$ such that for all $\lambda \in [0,1]$
            \[
                \mu_\lambda = (\rT_\lambda)_\sharp\mu_0
                \qquad\text{where}\qquad
                \rT_\lambda : = \pi\circ\Phi\circ(V_0,\lambda\ell) : \cX_0 \to M,
            \]
            and such that the map
            \[
                \rT : = \rT_1 = \pi\circ\Phi\circ(V_0,\ell) : \cX_0 \to M
            \]
            is an optimal transport map between the endpoint measures $\mu_0$ and $\mu_1 = \rT_\sharp\mu_0$.
            We then define a family of measures $(\dot\mu_\lambda)_{0 \le \lambda \le 1}$ on $SM$ by
            \[
                \dot\mu_\lambda : = (\Phi\circ(V_0,\lambda\ell))_\sharp\mu_0, \qquad \lambda \in [0,1].
            \]
            Note that
            \[
                \pi_\sharp\dot\mu_\lambda = \mu_\lambda, \qquad \lambda \in [0,1].
            \]
            We refer to the function $\ell$ as the \emph{duration function} of the displacement interpolation $(\mu_\lambda)$. Intuitively, $\ell(x_0)$ is the proper time elapsed along the worldline of a transported particle whose trajectory begins at $x_0$. A displacement interpolation is called \emph{monotone} if the initial transport measure $\tilde\mu_0$ may be chosen monotone.
        \end{definition}

        The following proposition was proved in~\cite{AssoulineManini}.
        
        \begin{proposition}\label{prop:diexistence}
            Let $(\mu_0,\mu_1) \in \sP_A$. Then there is a unique monotone displacement interpolation $(\mu_\lambda)_{0 \le \lambda \le 1}$ between $\mu_0$ and $\mu_1$, and the pair $(V_0,\ell)$ inducing it is determined $\mu_0$-almost everywhere.
        \end{proposition}

    \subsection{Displacement convexity}

        As discussed in Section~\ref{sec:weighted}, we endow $M$ with
        a weighted measure
        $\mm = e^{-\psi}\Vol_g$, where $\psi : M \to \RR$ is smooth
        and $\Vol_g$ is the volume measure; we will refer to $\mm$ as
        the \emph{reference measure}.
        The \emph{relative entropy} of an absolutely
        continuous probability measure $\mu = f\mm$ with respect to $\mm$ is defined by
        \[
            \Ent\left[\mu|\mm\right] : = \int_M \log f\, \de\mu = \int_M f\log f\, \de \mm.
        \]

        Given a monotone displacement interpolation
        $(\mu_\lambda)_{0 \le \lambda \le 1}$ and $k \in \RR$, we say
        that $\Ent[\,\cdot\,|\mm]$ is $k$-\emph{displace\-ment convex}
        along $(\mu_\lambda)$ if for all $\lambda \in [0,1]$,
        \begin{equation}\label{eq:DC}
            \Ent\left[
                \mu_\lambda|\mm
                \right]
            \leq
            (1-\lambda)
            \Ent\left[\mu_0|\mm\right]
            +
            \lambda
            \Ent\left[\mu_1|\mm\right]
            -
            \frac{k}{2} 
            \lambda(1-\lambda)
            \int_M \ell^2\,\de\mu_0,
        \end{equation}
        where $\ell$ is the duration function associated to $(\mu_\lambda)$, which is uniquely determined $\mu_0$-almost everywhere by Proposition~\ref{prop:diexistence}.

        \begin{remark*}\leavevmode
            Unlike in optimal transport with costs arising from metrics (Riemannian, Finslerian or Lorentzian), the duration $\ell$ is in general distinct from the cost $\cc(\,\cdot\,,\rT\,\cdot\,)$.
        \end{remark*}

        The next theorem characterizes lower bounds on the Ricci
        curvature for the electromagnetic Lagrangian (see
        Definition~\ref{def:electromagnetic-ricci-curvature}) in terms
        of displacement convexity of the entropy.
        The theorem is stated for a given open set $B\subset SM$,
        because, as Remark~\ref{rem:RicFunbounded} points out, Ricci
        curvature is often unbounded from below.

        \begin{theorem}[Electromagnetic displacement convexity]\label{thm:DC}
            Let $(M,g)$ be a globally hyperbolic, time-oriented Lorentzian manifold, let $\mm$ be a measure on $M$ with a smooth density, let $A$ be a one-form on $M$, and let $F = \de A$.
            For every relatively open set $B \subseteq SM$ and every $k \in \RR$, the following are equivalent:
            \begin{enumerate}
            \item\label{item:lower-bound-ricci}
              $\Ric_{F,\mm} \ge k$ on the set $B$.
            \item\label{item:curvature-dimension}
              $\Ent[\,\cdot\,|\mm]$ is $k$-displacement convex
              with respect to $\mm$ along every monotone displacement
              interpolation $(\mu_\lambda)_{0 \le \lambda \le 1}$ such that
              $\dot\mu_\lambda(B) = 1$ for all $\lambda\in[0,1]$.

            \end{enumerate}
        \end{theorem}

        \begin{remark}
          We point out that for the
          implication~\ref{item:curvature-dimension}$\implies$\ref{item:lower-bound-ricci}
          in Theorem~\ref{thm:DC},
          we can weaken the global hyperbolicity assumption to strong
          causality.
          Indeed, for any given $x\in M$, strong causality provides a
          causally convex, globally hyperbolic neighborhood $U$; then
          we apply the theorem to the manifold $U$ and the set
          $B\cap \pi^{-1}(U)$ deducing the lower bound on the Ricci
          curvature on $B\cap \pi^{-1}(U)$.
        \end{remark}

        Theorem~\ref{thm:main} follows from Theorem~\ref{thm:DC} by setting $\mm = \Vol_g$.

        \medskip
        In order to prove Theorem~\ref{thm:DC} we shall need the following result,
        which is modeled after Klartag's needle decomposition theorem~\cite{Kl17}
        and proved in the companion paper~\cite{AssoulineManini}.
        For similar results in other settings see~\cite{Ohta17,CavallettiMondino17,CavallettiMondino24,BraunMcCann24,Assouline24}. 
        
        \begin{theorem}[\text{\cite[Theorems~4.1 and~5.3]{AssoulineManini}}]\label{prop:ND}
            
            Let $(\mu_\lambda)_{0 \le \lambda \le 1}$ be a monotone displacement interpolation, and denote by $f_\lambda$ the density of $\mu_\lambda$ with respect to $\mm$.
            Then there exist a family $\Gamma = \{\gamma : (0,\ell_\gamma) \to M\}$ of pairwise-disjoint action-minimizing solutions
            to the Lorentz force equation~\eqref{eq:lorentz},
            a probability measure $\nu$ on $\Gamma$,
            and a family $\{m_\gamma\}_{\gamma \in \Gamma}$ of Borel probability measures on the real line, such that the following hold.
            \begin{enumerate}
                \item
                      For $\nu$-almost every $\gamma \in \Gamma$, the measure $m_\gamma$ is concentrated on the interval $(0,\ell_\gamma)$ and has a smooth positive density $e^{-\psi_\gamma}$ with respect to the Lebesgue measure.


                \item\label{item:HJneedleem}
                      For $\nu$-almost every $\gamma \in \Gamma$, for every $\tau\in (0,\ell_\gamma)$ there exists a neighborhood $U$ of $\gamma(\tau)$ and a smooth solution $u:U \to \RR$ to the Hamilton{--}Jacobi equation~\eqref{HJeq} such that the vector field $V : =  -\nabla u - A^\sharp$ satisfies
                      \begin{equation}
                        \label{eq:derivative-psi}
                        \dot\gamma = V
                        \quad \text{ and }
                        \quad
                        -\dot\psi_\gamma
                        =
                        (\div_\mm V)\circ\gamma
                        \qquad
                        \text{ on }
                        \gamma^{-1}(U)
                        .
                      \end{equation}
                    \item\label{item:ordering}
                      For $\nu$-almost every $\gamma \in \Gamma$, the measures
                      \begin{equation}
                        m_{\gamma,0} := (f_0\circ\gamma)\, m_\gamma
                        \qquad \text{and} \qquad
                        m_{\gamma,1} := (f_1\circ\gamma)\, m_\gamma
                      \end{equation}
                      on $(0,\ell_\gamma)$ have the same mass, and the family
                      \[
                          m_{\gamma,\lambda} := (f_\lambda\circ\gamma)\,m_\gamma
                      \]
                      is the one-dimensional displacement interpolation between $m_{\gamma,0}$ and $m_{\gamma,1}$ for the quadratic cost on $(0,\ell_\gamma)$;
                      that is, $m_{\gamma,\lambda} = (\rT_{\gamma,\lambda})_\sharp m_{\gamma,0}$,
                      where $\rT_{\gamma,\lambda} := (1-\lambda)\,\id + \lambda\rT_\gamma$ and $\rT_\gamma$
                      is the nondecreasing map pushing $m_{\gamma,0}$ forward to $m_{\gamma,1}$.
            \end{enumerate}
            Each measure $\mu_\lambda$ disintegrates as
            \begin{equation}\label{eq:mulambdadisint}
                \mu_\lambda = \int_\Gamma \gamma_\sharp m_{\gamma,\lambda}\,\de\nu(\gamma), \qquad 0 \le \lambda \le 1,
            \end{equation}
            and each measure $\dot\mu_\lambda$ disintegrates as
            \begin{equation}\label{eq:dotmudisint}
                \dot\mu_\lambda = \int_\Gamma \dot\gamma_\sharp\, m_{\gamma,\lambda}\,\de\nu(\gamma), \qquad 0 \le \lambda \le 1,
            \end{equation}
            where $\dot\gamma$ is viewed as a map into $SM$.
            The pair $(V_0,\ell)$ is determined $\mu_0$-almost everywhere by
            \begin{equation}\label{eq:V0elldef}
                V_0\vert_{\gamma(\tau_0)} = \dot\gamma(\tau_0)
                \qquad\text{and}\qquad
                \ell(\gamma(\tau_0)) = \rT_\gamma(\tau_0) - \tau_0,
            \end{equation}
            for $\nu$-almost every $\gamma \in \Gamma$, for $m_{\gamma,0}$-almost every $\tau_0$.
        \end{theorem}

    Equation~\eqref{eq:derivative-psi} implies that the
    log-density of the disintegrated measures satisfies a
    Riccati-like inequality.
    Indeed, differentiating Equation~\eqref{eq:derivative-psi} gives
    \begin{equation}
    \label{eq:lower-bound-curvature-needle}
    \ddot\psi_\gamma
    =
    -
    V
    (\div_{\mm}V
    )
    \overset{\text{\eqref{eq:WeightedBochner}}}
    \geq
    \Ric_{F,\mm}(\dot\gamma) \qquad 
    \text{for $\nu$-a.e.\ $\gamma \in \Gamma$}
    \end{equation}
    (this property can be seen as an electromagnetic analogue of the 
    $\CD^1(K,\infty)$ condition~\cite{CaMi21}).
        \begin{lemma}\label{lem:entropydisintegration}
            Under the notation of Theorem~\ref{prop:ND}, for every $0 \le \lambda \le 1$,
            \[
                \Ent\left[\mu_\lambda|\mm\right] = \int_\Gamma \Ent[m_{\gamma,\lambda}|m_\gamma]\,\de\nu(\gamma).
            \]
        \end{lemma}
        \begin{proof}
            By Theorem~\ref{prop:ND}, $m_{\gamma,\lambda} = (f_\lambda\circ\gamma)\,m_\gamma$ for $\nu$-almost every $\gamma \in \Gamma$ and every $0 \le \lambda \le 1$.
            Hence, by~\eqref{eq:mulambdadisint},
            \begin{align*}
                \Ent\left[\mu_\lambda|\mm\right] & = \int_M \log f_\lambda\,\de\mu_\lambda
                \\
                & = \int_\Gamma \int_{(0,\ell_\gamma)} \log f_\lambda(\gamma(\tau))\,\de m_{\gamma,\lambda}(\tau)\,\de\nu(\gamma)                           \\
                & = \int_\Gamma \Ent[m_{\gamma,\lambda}|m_\gamma]\,\de\nu(\gamma)
            \end{align*}
            for every $0 \le \lambda \le 1$.
        \end{proof}
        \begin{proof}[Proof of Theorem~\ref{thm:DC}]
            Suppose that $\Ric_{F,\mm}\ge k$ on the set $B$, and let $(\mu_\lambda)_{0 \le \lambda \le 1}$ be a monotone displacement interpolation such that $\dot\mu_\lambda(B) = 1$ for all $\lambda\in[0,1]$.
            Let $\Gamma$, $\nu$, $\{m_\gamma\}_{\gamma \in \Gamma}$ be as in Theorem~\ref{prop:ND}.
            By~\eqref{eq:lower-bound-curvature-needle},
            \[
              \ddot\psi_\gamma(\tau)
              \geq k
              ,\qquad
              \text{ on }
              \overline{\dot\gamma^{-1}(B)}
            \]
            (we are allowed to take the closure of $\dot\gamma^{-1}(B)$
            in $(0,\ell_\gamma)$ because $\ddot\psi_\gamma$ is continuous).
            By~\eqref{eq:dotmudisint}, the assumption
            $\dot\mu_\lambda(B) = 1$ implies that, for every $\lambda\in[0,1]$,
            the measure $m_{\gamma,\lambda} = (\rT_{\gamma,\lambda})_{\sharp}m_{\gamma,0}$ is concentrated on $\overline{\dot\gamma^{-1}(B)}$ for $\nu$-a.e.\ $\gamma \in \Gamma$.
            Applying this for rational $\lambda$, and using that $\rT_{\gamma,\lambda}$ is affine in $\lambda$, we can swap the quantifiers: for $\nu$-a.e.\ $\gamma \in \Gamma$, the measure $m_{\gamma,\lambda}$ is concentrated on $\overline{\dot\gamma^{-1}(B)}$ for every $\lambda\in[0,1]$.

            \medskip
            By Theorem~\ref{prop:ND}\ref{item:ordering},
            the family $m_{\gamma,\lambda} = (f_\lambda\circ\gamma)\,m_\gamma$ is the one-dimensional displacement interpolation
            between $m_{\gamma,0}$ and $m_{\gamma,1}$ with respect to the quadratic cost on $\RR$.
            Since $\ddot\psi_\gamma\ge k$ on $\bigcup_{\lambda\in[0,1]}\supp m_{\gamma,\lambda}$,
            one-dimensional displacement convexity (see~\cite{St06-2}) implies that, for every $0 \le \lambda \le 1$,
            \begin{multline*}
                \Ent[m_{\gamma,\lambda}|m_\gamma] \le (1-\lambda)\Ent[m_{\gamma,0}|m_\gamma] + \lambda\Ent[m_{\gamma,1}|m_\gamma]
                \\
                - \frac{k}{2}\cdot\lambda(1-\lambda)\cdot\int(\rT_\gamma(\tau_0) - \tau_0)^2\de m_{\gamma,0}(\tau_0).
            \end{multline*}

            Hence, by Lemma~\ref{lem:entropydisintegration}, for every $0 \le \lambda \le 1$,
            \begin{align*}
                \Ent\left[\mu_\lambda|\mm\right] & =  \int_\Gamma \Ent[m_{\gamma,\lambda}|m_\gamma]\,\de\nu(\gamma)                                                       \\
                & \le \int_\Gamma \bigg((1-\lambda)\Ent[m_{\gamma,0}|m_\gamma] + \lambda\Ent[m_{\gamma,1}|m_\gamma]               \\
                & \qquad  - \frac{k}{2}\cdot\lambda(1-\lambda)\cdot\int(\rT_\gamma(\tau_0) - \tau_0)^2\de m_{\gamma,0}(\tau_0)\bigg)\,\de\nu(\gamma) \\
                & = (1-\lambda)\Ent\left[\mu_0|\mm\right] + \lambda\Ent\left[\mu_1|\mm\right] - \frac{k}{2}\cdot\lambda(1-\lambda)\cdot\int_M\ell^2\,\de\mu_0,
            \end{align*}
            where in the last step we used~\eqref{eq:V0elldef} and~\eqref{eq:mulambdadisint}.

            \medskip
            Conversely, suppose that~\eqref{eq:DC} holds for every monotone displacement interpolation such that $\dot\mu_\lambda(B) = 1$ for all $\lambda\in[0,1]$.
            Let $v \in B$ and denote its basepoint by $x \in M$.
            We need to show that $\Ric_{F,\mm}(v) \ge k$.

            \medskip
            By Proposition~\ref{prop:WeightedBochner}, there exists a neighborhood $U \ni x$ and a smooth solution $u:U \to \RR$ to the Hamilton{--}Jacobi equation~\eqref{HJeq} such that the vector field $V : =  -\nabla u - A^\sharp$ satisfies
            \begin{equation}\label{eq:VdivV0}
                V\vert_x = v \qquad \text{and} \qquad (V\div_\mm V)(x) + \Ric_{F,\mm}(v) = 0.
            \end{equation}

            Assume by contradiction that $\Ric_{F,\mm}(v) < k$.
            Then, by shrinking $U$ if necessary, we may assume that
            \begin{equation}\label{eq:Vconverse}
                V\div_\mm V > -k \,\, \text{ on $U$ }
                \qquad \text{and} \qquad
                V\vert_U \subseteq B,
            \end{equation}
            and that $U$ is contained in a convex neighborhood $W$; such a $W$ exists by~\cite[Proposition~5.7]{ONeill83}.
            Since $V$ is a nowhere-vanishing vector field, by shrinking $U$ further we may also assume that $U$ is the domain of local coordinates $(t,y^1, \ldots, y^{n-1})$ in which $V = \partial_t$.
            By strong causality~\cite[Def.~14.11]{ONeill83}, there exists an open set $U'\subseteq U$ containing $x$ such that every causal curve with endpoints in $U'$ is contained in $U$.
            Consequently, no null geodesic joins two chronologically related points $x_0, x_1$ of $U'$. Indeed, such a geodesic, as well as a timelike curve from $x_0$ to $x_1$, would be a causal curve with endpoints in $U'$, hence contained in $U\subseteq W$. Since $W$ is convex, the geodesic would then be the geodesic segment in $W$ joining $x_0$ to $x_1$, which is timelike (see~\cite[Lemma~14.2]{ONeill83}), a contradiction. Hence $(U'\times U')\cap\I\subseteq\I_A$, and by~\cite[Lemma~6.3]{AssoulineManini} (cf.~\cite[Theorem 1.1]{MinguzziSanchez06}) any two chronologically related points of $U'$ are joined by a minimizing extremal, which is timelike, has unit speed and is contained in $U$.

            \medskip
            Identifying $U$ with its image under the coordinate chart, write $\de\mm = e^{-\chi}\de t\wedge \de y^1 \wedge \cdots \wedge \de y^{n-1}$ for $\chi:U\to\RR$.
            Since $\div_\mm\partial_t = -\partial_t\chi$, we have
            \[
                \partial_t^2\chi = -\partial_t \div_\mm\partial_t = -V\div_\mm V < k \qquad \text{on $U$.}
            \]

            Hence we may choose $\eps,h>0$ such that
            \[
                [0,\eps+h]\times[0,\eps]^{n-1} \subseteq U'
                \qquad \text{and} \qquad
                \partial_t^2\chi<k \quad \text{ on } [0,\eps+h]\times[0,\eps]^{n-1},
            \]
            and set
            \[
                \cX_0 : = [0,\eps]^{n}.
            \]

            \medskip
            Define
            \[
                \rT_\lambda(t,y):=(t+\lambda h,y), \qquad (t,y) \in \cX_0,
            \]
            and, for $\lambda \in [0,1]$,
            denote by $\mu_\lambda$ the normalized Lebesgue measure on $\rT_\lambda(\cX_0) = ([0,\eps]+\lambda h)\times[0,\eps]^{n-1}$.
            If $\eps$ is sufficiently small relative to $h$
            then $x_0 \ll x_1$ for every $x_0 \in \cX_0$ and every $x_1 \in \cX_1 : = \rT_1(\cX_0)$,
            so since both $\cX_0$ and $\cX_1$ are contained in $U'$,
            we have $\cX_0\times\cX_1\subseteq\I_A$, whence
            $(\mu_0,\mu_1)\in\sP_A$.
            Define
            \[
                (V_0,\ell) : = (V\vert_{\cX_0},h).
            \]

            By Lemma~\ref{lem:VLFE}, the integral curves of $V$ solve~\eqref{eq:LF0}, so that $\gamma_{V_0\vert_x}(\lambda h) = \rT_\lambda(x)$ and $\dot\gamma_{V_0\vert_x}(\lambda h) = V\vert_{\rT_\lambda(x)}$ for every $x \in \cX_0$.
            Since its duration $\ell\equiv h$ is constant, the initial transport measure $\tilde\mu_0$ is monotone: if $\Phi(V\vert_x,\tau) = V\vert_y$ with $\tau\ge0$, then $\ell(x) = h \le h + \tau = \ell(y) + \tau$.

            \medskip

            Let $x_0,x_1 \in U'$ with $x_0 \ll x_1$.
            By our choice of $U'$, they are joined by a minimizing extremal $\gamma:[0,\ell]\to U$, which is timelike and has unit speed.
            Then $L(\dot\gamma) = -1 - A(\dot\gamma)$, while $\de u(\dot\gamma) = -\langle V,\dot\gamma\rangle - A(\dot\gamma)$ by the definition of $V$, and $\langle V,\dot\gamma\rangle \ge 1$ by the reverse Cauchy{--}Schwarz inequality.
            Hence $L(\dot\gamma) \ge \de u(\dot\gamma)$, and integrating,
            \begin{equation}\label{eq:calibration}
                \cc(x_0,x_1) = \rS[\gamma] \ge \int_0^\ell \de u(\dot\gamma(\tau))\,\de\tau = u(x_1) - u(x_0).
            \end{equation}

            If moreover $x_1 = \rT_1(x_0)$, then the integral curve $\eta$ of $V$ joining $x_0$ to $x_1$ is causal with endpoints in $U'$, hence contained in $U$, and satisfies $L(\dot\eta) = \de u(\dot\eta)$, so that $\cc(x_0,x_1) \le \rS[\eta] = u(x_1) - u(x_0)$; combined with~\eqref{eq:calibration}, this gives equality.
            Since $\eta = \gamma_{V_0\vert_{x_0}}\vert_{[0,h]}$, this means that $(V_0\vert_{x_0},h)\in\mmz$ for every $x_0 \in \cX_0$, so that $\tilde\mu_0 = (V_0,\ell)_\sharp\mu_0$ is indeed an initial transport measure.
            Therefore every coupling $\coupling$ of $\mu_0$ and $\mu_1$ satisfies
            \[
                \int_{M\times M}\cc\,\de\coupling
                \ge
                \int_M u\,\de\mu_1 - \int_M u\,\de\mu_0
                =
                \int_M \cc(x_0,\rT_1(x_0))\,\de\mu_0,
            \]
            so $\rT_1$ is an optimal transport map between $\mu_0$ and $\mu_1$.
            Thus $(\mu_\lambda)$ is a displacement interpolation.
            In particular, $\dot\mu_\lambda = V_\sharp\mu_\lambda$, whence $\dot\mu_\lambda(B) = 1$ for all $\lambda \in [0,1]$ by~\eqref{eq:Vconverse}.

            \medskip
            Finally,
            \[
                \Ent[\mu_\lambda|\mm]
                = -n\log\eps + \frac{1}{\eps^n}\int_{[0,\eps]^n}\chi(t+\lambda h,y)\,\de t\,\de y
            \]
            and therefore
            \[
                \frac{\de^2}{\de\lambda^2}\Ent[\mu_\lambda|\mm]
                = \frac{h^2}{\eps^n}\int_{[0,\eps]^n}\partial_t^2\chi(t+\lambda h,y)\,\de t\,\de y
                < kh^2.
            \]
            By integrating twice with respect to $\lambda$ we obtain a contradiction with~\eqref{eq:DC}.
        \end{proof}

    \subsection{Variable charge-to-mass ratio and detection of the sign of the current}\label{sec:chargesign}

        The Lorentz force equation~\eqref{eq:lorentz} describes the motion of a particle of unit charge-to-mass ratio in the electromagnetic field $F$.
        Changing the charge-to-mass ratio to some other $s \in \RR$ has the same effect on the equations of motion as multiplying the electromagnetic field $F$ by a factor of $s$,
        Thus, for $s \in \RR$, a \emph{displacement interpolation for the charge-to-mass ratio $s$} will be simply a displacement interpolation in which $A$ is replaced by $sA$ in the Lagrangian~\eqref{eq:Ldef}, and therefore $F$ is replaced by $sF$.

        \medskip
        Propositions~\ref{prop:smalls} and~\ref{prop:diexistence} imply:

        \begin{proposition}\label{prop:smallsdi}
            Let $(\mu_0,\mu_1) \in \sP_\ll$. There exists $s_1 > 0$ such that for every $s \in (-s_1,s_1)$ there is a unique monotone displacement interpolation $(\mu_\lambda)_{0 \le \lambda \le 1}$ for the charge-to-mass ratio $s$ between $\mu_0$ and $\mu_1$, and the pair $(V_0,\ell)$ inducing it is determined $\mu_0$-almost everywhere.
        \end{proposition}

        The following result shows that, on a Ricci-flat spacetime, displacement convexity for small charge-to-mass ratios detects the time orientation of the current $J = -\delta F$ wherever it is timelike.
        Theorem~\ref{thm:intro-current} is the special case of Minkowski spacetime, see Section~\ref{sec:mink}.

        \begin{theorem}\label{thm:current}
            Suppose that $(M,g)$ is Ricci flat.
            Let $U\subseteq M$ be a precompact open set such that the current $J = -\delta F$ is timelike on $\overline U$.
            Fix $0 < \sigma < 1$ and a continuous future-directed unit timelike vector field $Z$ on $\overline U$, and let $B_\sigma$ be the set of $v \in SM$ based in $U$ with speed less than $\sigma$ relative to $Z$.
            \begin{enumerate}
                \item\label{item:current-future} If $J$ is future-directed on $\overline U$, then there exists $s_0>0$ such that
                for every $-s_0 < s \le 0$, $\Ent$ is displacement convex along every monotone displacement interpolation $(\mu_\lambda)$ for the charge-to-mass ratio $s$ with $\dot\mu_\lambda(B_\sigma) = 1$ for all $\lambda \in [0,1]$.
                In fact, one can take
                \[
                    s_0 := \inf_{\overline{B_\sigma}} \frac{J}{\left(\tfrac12 F^2 - \tfrac14\langle F,F\rangle \right)_+},
                \]
                with the convention $a/0 := +\infty$ for $a > 0$.
                \item\label{item:current-past} If $J$ is past-directed at some point of $\overline U$, then for every $s_0 > 0$ there exist $-s_0 < s < 0$ and a monotone displacement interpolation $(\mu_\lambda)$ for the charge-to-mass ratio $s$ with $\dot\mu_\lambda(B_\sigma) = 1$ for all $\lambda \in [0,1]$, along which $\Ent$ is not displacement convex.
            \end{enumerate}
            The same holds with $J$ and $s$ replaced by $-J$ and $-s$, respectively.
        \end{theorem}

        \begin{proof}
            Since $\Ric \equiv 0$ and $\mm = \Vol_g$, for every $v \in SM$ and every $s \in \RR$,
            \begin{equation}\label{eq:RicsFsplit}
                \Ric_{sF}(v) = -s\,J(v) - s^2\left(\tfrac12 F^2 - \tfrac14\langle F,F\rangle \right)(v).
            \end{equation}

            \begin{enumerate}
            \item
            The set $B_\sigma$ is a relatively open precompact subset of $SM$ whose closure consists of future-directed unit vectors based in $\overline U$ and having speed at most $\sigma$ relative to $Z$.
            Hence, since $J$ is future-directed and nowhere vanishing on $\overline U$, it is strictly positive on the closure of $B_\sigma$, whence $s_0 > 0$.
            Let $-s_0 < s \le 0$.
            By the definition of $s_0$ we have $\lvert s\rvert\left(\tfrac12 F^2 - \tfrac14\langle F,F\rangle\right)_+ \le J$ on $B_\sigma$, so by~\eqref{eq:RicsFsplit},
            \[
                \Ric_{sF} = \lvert s\rvert\Big(J - \lvert s\rvert\left(\tfrac12 F^2 - \tfrac14\langle F,F\rangle\right)\Big) \ge 0 \qquad \text{on $B_\sigma$.}
            \]
            The desired claim now follows from Theorem~\ref{thm:DC}.

            \item
            Suppose that $J$ is past-directed at some point of $\overline U$.
            Since $J$ is continuous and timelike on $\overline U$, it is past-directed at some $x \in U$, and then $J(Z\vert_x) < 0$.
            Set $v := Z\vert_x$; clearly $v \in B_\sigma$.
            By~\eqref{eq:RicsFsplit}, $\Ric_{sF}(v) < 0$ for all sufficiently small $s<0$,
            and the claim follows from Theorem~\ref{thm:DC}.
            \end{enumerate}

            The last assertion follows by applying~\ref{item:current-future} and~\ref{item:current-past} to $-A$ in place of $A$, since this replaces $F$ and $J$ by $-F$ and $-J$, and a displacement interpolation for the charge-to-mass ratio $s$ with respect to $A$ is one for the charge-to-mass ratio $-s$ with respect to $-A$.
        \end{proof}

\section{Minkowski spacetime}\label{sec:mink}

        Let $M := \RR^{1,3}$ be Minkowski spacetime with the standard metric
        \[
            g = \de\rt^2 - \de\xx^2 - \de\yy^2 - \de\zz^2.
        \]
        
        We write every $v \in TM$ as $v = v^\rt\partial_\rt + \bv$ where $\de \rt(\bv) = 0$, and view the component $\bv$ as a vector in $\RR^3$.
        Thus $\bv$ is the spatial componenet of the four-vector 
        $v$ in the reference frame $\partial_t$,
        and its velocity as measures by $\partial_t$ is
        $\bv/v^\rt$.
        In particular, we view tangent vectors $v$ with $\de \rt(v) = 0$ as vectors in $\RR^3$, and vector fields annihilated by $\de\rt$ as time-dependent vector fields on $\RR^3$.
        On $\RR^3$ we use the Euclidean dot product $\cdot$, norm $|\cdot|$ and cross product $\times$.

        \medskip
        In classical electromagnetism, the electric field $\bE$, the magnetic field $\bB$ and the current density $\bj$ are time-dependent vector fields on $\RR^3$, the charge density $\rho$ is a function on $M$, and Maxwell's equations hold:
        \begin{equation}\label{eq:maxwell}
            \div_{\RR^3}\bB = 0,
            \qquad
            \partial_\rt\bB + \mathrm{curl}_{\RR^3}\bE = 0,
            \qquad
            \div_{\RR^3}\bE = \rho,
            \qquad
            \mathrm{curl}_{\RR^3}\bB - \partial_\rt\bE = \bj,
        \end{equation}
        where $\div_{\RR^3}$ and $\mathrm{curl}_{\RR^3}$ are the divergence and curl operators on $\RR^3$.
        Writing $\bE = E^\xx\partial_\xx + E^\yy\partial_\yy + E^\zz\partial_\zz$ and $\bB = B^\xx\partial_\xx + B^\yy\partial_\yy + B^\zz\partial_\zz$, let
        \begin{equation}\label{eq:FMink}
            F := \de\rt\wedge(E^\xx\,\de\xx + E^\yy\,\de\yy + E^\zz\,\de\zz) - B^\xx\,\de\yy\wedge \de\zz - B^\yy\,\de\zz\wedge \de\xx - B^\zz\,\de\xx\wedge \de\yy,
        \end{equation}
        and let 
        \[
            J := \rho\,\de\rt + \bj^\flat.
        \]

        Every two-form on $M$ is of the form~\eqref{eq:FMink} for unique $\bE$ and $\bB$.
        The first two equations in~\eqref{eq:maxwell} are equivalent to $\de F = 0$, and the last two to $J = -\delta F$.
        Moreover, $\langle F,F\rangle = 2\left(|\bB|^2 - |\bE|^2\right)$, and for every $v = v^\rt\partial_\rt + \bv \in TM$,
        \begin{equation}\label{eq:FsharpMink}
            F^\sharp v = (\bE\cdot\bv)\,\partial_\rt + v^\rt\,\bE + \bv\times\bB.
        \end{equation}

        In particular, $\bE = F^\sharp\partial_\rt$ and $\rho = J(\partial_\rt)$ are the electric field and the charge density measured in the reference frame $\partial_\rt$ in the sense of~\eqref{eq:elemagV}.

        \begin{proof}[Proof of Theorem~\ref{thm:intro-magnetic}]
            The assumptions $\iota_{\partial_{\rt}}F \equiv 0$ and
            $\delta F \equiv 0$ are equivalent to $\bE \equiv 0$ and
            $J \equiv 0$, respectively.
            Hence $\langle F,F\rangle = 2|\bB|^2$, and $F^\sharp v = \bv\times\bB$ by~\eqref{eq:FsharpMink}, so that $F^2(v,v) = -\langle F^\sharp v,F^\sharp v\rangle = |\bB\times\bv|^2$. Since moreover $\Ric \equiv 0$ and $\delta F \equiv 0$, the definition~\eqref{eq:Kadef} of $\Ric_F$ gives
            \begin{equation}\label{eq:RicFmagnetic}
                \Ric_F(v)
                =
                \tfrac12\left(|\bB|^2 - |\bB\times\bv|^2\right), \qquad v = v^\rt\partial_\rt + \bv \in S\RR^{1,3}.
            \end{equation}

            Let $W$ be the set of vectors $v \in SM$ with speed less
            than $1/\sqrt2$ relative to $\partial_\rt$,
            i.e.
            \begin{equation}
              W
              :=
              \big\{
              v
              =
              v^\rt\partial_{\rt} + \bv
              \in S \RR^{1,3}
              :
              |\bv| / v^\rt
              < 1/\sqrt2
              \big\}
              =
              \big\{
              v
              =
              v^\rt\partial_{\rt} + \bv
              \in S \RR^{1,3}
              :
              |\bv|
              < 1
              \big\}
              .
            \end{equation}
            
            Since
            $|\bB\times\bv| \le |\bB|\,|\bv|$,~\eqref{eq:RicFmagnetic}
            gives $\Ric_F \ge 0$ on $W$.
            Let $(\mu_\lambda)$ be a monotone displacement
            interpolation such that $\dot\mu_0(W) = 1$,
            and let $(V_0,\ell)$ denote the corresponding pair as in
            Definitions~\ref{def:initial} and~\ref{def:di}.
            Since $\iota_{\partial_\rt}F \equiv 0$, the function $\langle\dot\gamma,\partial_\rt\rangle$ is constant along every solution $\gamma$ of the Lorentz force equation~\eqref{eq:lorentz}, and hence so is the speed of $\dot\gamma$ relative to $\partial_\rt$.
            Therefore $\dot\mu_\lambda(W) = 1$ for all $\lambda \in [0,1]$.
            The conclusion now follows from Theorem~\ref{thm:main} with $k = 0$.
        \end{proof}

        The threshold $1/\sqrt{2}$ in Theorem~\ref{thm:intro-magnetic} is sharp in the sense that, at any point where $\bB\ne0$, for every $b \in(1/\sqrt2,1)$ there exists a future-directed unit vector $v = v^\rt\partial_\rt + \bv$ with speed $b$ relative to $\partial_\rt$ and $\bB\cdot\bv=0$,
        and for this vector $\Ric_F(v)<0$ by~\eqref{eq:RicFmagnetic}.
        Consequently, by Theorem~\ref{thm:main}, the conclusion of Theorem~\ref{thm:intro-magnetic} is false if $1/\sqrt2$ is replaced by any $b \in (1/\sqrt2,1)$.

        \medskip

        \begin{proof}[Proof of Theorem~\ref{thm:intro-coulomb}]
            Let $A'$ be a smooth one-form on $\RR^{1,3}$ agreeing with $A$ on $U_{r_1}$, and set $F' := \de A'$.
            On $U_{r_1}$ we have $F' = F$, and $F$ is of the form~\eqref{eq:FMink} with $\bB = 0$ and
            \[
                \bE = \frac{q_0}{r^2}\,\partial_r.
            \]

            By~\eqref{eq:maxwell}, $\rho = \div_{\RR^3}\bE = 0$ and $\bj = \mathrm{curl}_{\RR^3}\bB - \partial_\rt\bE = 0$, i.e. $J = 0$, on $U_{r_1}$.
            Let $v = v^\rt\partial_\rt + \bv \in B_{r_1,\sigma}$.
            By~\eqref{eq:FsharpMink}, $F^\sharp v = (\bE\cdot\bv)\,\partial_\rt + v^\rt\,\bE$, and therefore
            \[
                F^2(v,v)
                =
                -\langle F^\sharp v,F^\sharp v\rangle
                =
                (v^\rt)^2|\bE|^2 - (\bE\cdot\bv)^2
                =
                |\bE|^2 + |\bE\times\bv|^2,
            \]
            where we used $(v^\rt)^2 = 1 + |\bv|^2$ and $|\bE|^2|\bv|^2 = (\bE\cdot\bv)^2 + |\bE\times\bv|^2$.
            Since moreover $\Ric \equiv 0$, $\delta F = -J = 0$, $\langle F,F\rangle = -2|\bE|^2$ and $|\bE\times\bv| = |\bE|\,v_\perp$ on $U_{r_1}$, the definition~\eqref{eq:Kadef} of $\Ric_F$ gives
            \[
                \Ric_{F'}(v)
                =
                -|\bE|^2 - \tfrac12|\bE\times\bv|^2
                =
                -\frac{q_0^2}{r^4}\left(1 + \frac{v_\perp^2}{2}\right)
                \qquad \text{for $v \in B_{r_1,\sigma}$.}
            \]

            Therefore $\Ric_{F'} \ge k(Q,r_1,\sigma)$ on $B_{r_1,\sigma}$ if and only if
            \[
                \frac{q_0^2}{r^4}\left(1 + \frac{v_\perp^2}{2}\right)
                \le
                \frac{Q^2}{r_1^4}\left(1 + \frac{\sigma^2}{2}\right)
                \qquad \text{for all $v \in B_{r_1,\sigma}$.}
            \]

            The supremum of the left-hand side over $B_{r_1,\sigma}$ is $\frac{q_0^2}{r_1^4}\bigl(1+\frac{\sigma^2}{2}\bigr)$, so this holds if and only if $q_0^2 \le Q^2$.
            Theorem~\ref{thm:main}, applied to $A'$, now gives the equivalence between~\ref{item:coulomb-charge} and~\ref{item:coulomb-convexity}.
        \end{proof}

        \begin{remark*}
            Strictly speaking, the manifold $\RR\times(\RR^3\setminus\{0\})$ is not globally hyperbolic.
            The displacement interpolations in~\ref{item:coulomb-convexity} are thus understood to take place in Minkowski spacetime $\RR^{1,3}$, with $A$ replaced by an arbitrary smooth one-form on $\RR^{1,3}$ agreeing with $A$ on $U_{r_1}$ (the equivalence holds for every such choice).
        \end{remark*}

        \begin{proof}[Proof of Theorem~\ref{thm:intro-current}]
            On $\overline U$ we have $J^\sharp = \rho\,(\partial_\rt + \bZ) = \rho\sqrt{1-|\bZ|^2}\,Z$ with $\rho \ne 0$, so $J$ is timelike, and it is future-directed (resp.\ past-directed) exactly when $\rho > 0$ (resp.\ $\rho < 0$).
            Moreover, $Z$ is continuous on $\overline U$, and for $0 < \sigma < 1$ the set $B_\sigma$ of Theorem~\ref{thm:current} satisfies $\dot\mu_\lambda(B_\sigma) = 1$ if and only if $\mu_\lambda(U) = 1$ and $\dot\mu_\lambda$-almost every $v$ has speed less than $\sigma$ relative to $Z$.

            \medskip
            If $\rho > 0$ (resp.\ $\rho < 0$) on $\overline U$, then~\ref{item:current-convexity} holds by Theorem~\ref{thm:current}\ref{item:current-future} (resp.\ by Theorem~\ref{thm:current}\ref{item:current-future} with $J$ and $s$ replaced by $-J$ and $-s$).
            Conversely, suppose that~\ref{item:current-convexity} holds for all $-s_0 < s \le 0$.
            Then, by Theorem~\ref{thm:current}\ref{item:current-past}, applied with the same $\sigma$ and $s_0$, the current $J$ is nowhere past-directed on $\overline U$, i.e., $\rho > 0$ on $\overline U$.
            The case $0 \le s < s_0$ is identical, with $J$ and $s$ replaced by $-J$ and $-s$.
        \end{proof}

        \appendix

\section{Ricci curvature of the Kaluza{--}Klein metric}\label{app:KK}
    Let $(M,g)$ be a pseudo-Riemannian manifold, let $A\in\Omega^1(M)$, and set $F:=\de A$. On $\tilde M:=M\times S^1$, define
        \[
            \alpha:=\de\vphi-\pi^*A,
            \qquad\text{and}\qquad
            \tilde g:=\pi^*g-\alpha^2
        \]
        where $\pi:\tilde M\to M$ is the canonical projection. 
    \begin{lemma}\label{lem:KKRic}
        The Ricci curvature of the metric $\tilde g$ is given by
        \begin{equation}\label{eq:KKRic}
            \Ric_{\tilde g}
            =
            \pi^*\left(\Ric_g-\frac12F^2\right)
            +
            \frac12\left(\alpha\otimes\pi^*\delta F+\pi^*\delta F\otimes\alpha\right)
            +
            \left(\frac14\langle F,F\rangle \circ\pi\right)\alpha^2.
        \end{equation}
        Here $F^2:=\langle \,\cdot\,,\,F^\sharp F^\sharp\,\cdot\,\rangle_g$, and all musical isomorphisms, contractions, and the codifferential $\delta F=-\div F^\sharp$ on the right-hand side are taken with respect to $g$.
    \end{lemma}

    \begin{proof}
        For a vector field $X$ on $M$, denote by $X^H$ the vector field on $\tilde M$ satisfying
        \[
            \alpha(X^H)=0 \qquad \text{and} \qquad \de\pi(X^H)=X.
        \]

        Since $\de\alpha=-\pi^*F$,
        \[
            -F(X,Y)
            =
            -(\pi^*F)(X^H,Y^H)
            =
            \de\alpha(X^H,Y^H)
            =
            -\alpha([X^H,Y^H]),
        \]
        and therefore
        \begin{equation}\label{eq:KK-brackets}
            [X^H,Y^H]=[X,Y]^H+F(X,Y)\partial_\vphi
            \qquad\text{and}
            \qquad [X^H,\partial_\vphi]=0.
        \end{equation}

    The Koszul formula for the Levi-Civita connection $\widetilde\nabla$ of $\tilde g$ reads
        \begin{align*}
            2\langle\widetilde\nabla_{V_1}V_2,V_3\rangle_{\tilde g}
            &=
            V_1\langle V_2,V_3\rangle_{\tilde g}+V_2\langle V_3,V_1\rangle_{\tilde g}-V_3\langle V_1,V_2\rangle_{\tilde g}
            \\
            &\quad
            +\langle[V_1,V_2],V_3\rangle_{\tilde g}-\langle[V_2,V_3],V_1\rangle_{\tilde g}+\langle[V_3,V_1],V_2\rangle_{\tilde g},
        \end{align*}
        together with~\eqref{eq:KK-brackets} and the identity $\langle\,\cdot\,,\partial_\vphi\rangle_{\tilde g}=-\alpha$, give
        \begin{align}
            \widetilde\nabla_{X^H}Y^H
            &=
            (\nabla_XY)^H+\frac12F(X,Y)\partial_\vphi,
            \label{eq:KK-conn-XX}
            \\
            \widetilde\nabla_{X^H}\partial_\vphi
            =
            \widetilde\nabla_{\partial_\vphi}X^H
            &=
            -\frac12(F^\sharp X)^H,
            \label{eq:KK-conn-XU}
            \\
            \widetilde\nabla_{\partial_\vphi}\partial_\vphi
            &=
            0.
            \label{eq:KK-conn-UU}
        \end{align}

        Fix $x\in M$ and choose a basis $E_1,\ldots,E_n$ of $T_xM$ with
        \[
            \langle E_a,E_b\rangle_g=\epsilon^a\delta_{ab}
            \qquad\text{where}\qquad
            \epsilon^a:=\langle E_a,E_a\rangle_g\in\{1,-1\}.
        \]

        Then $E_1^H,\ldots,E_n^H,\partial_\vphi$ is pseudo-orthonormal for $\tilde g$ at the point $(x,\vphi)$, with signs $\epsilon^1,\ldots,\epsilon^n,-1$.
        Let $X,Y,Z,W$ be pairwise commuting vector fields near $x$. By~\eqref{eq:KK-conn-XX}{--}\eqref{eq:KK-conn-UU} and the definition of the Riemann curvature tensor $\Riem$,
        \begin{align*}
            \langle \Riem_{\tilde g}(Z^H,X^H)Y^H,W^H\rangle_{\tilde g}
            &=
            \langle \Riem_g(Z,X)Y,W\rangle_g
            +
            \frac14F(X,Y)F(Z,W)
            \\
            &\quad
            -
            \frac14F(Z,Y)F(X,W)
            +
            \frac12F(X,Z)F(Y,W),
            \\
            \langle \Riem_{\tilde g}(Z^H,X^H)\partial_\vphi,W^H\rangle_{\tilde g}
            &=
            -\frac12\langle(\nabla_ZF^\sharp)X,W\rangle_g
            +
            \frac12\langle(\nabla_XF^\sharp)Z,W\rangle_g,
            \\
            \Riem_{\tilde g}(Z^H,\partial_\vphi)\partial_\vphi
            &=
            -\frac14(F^\sharp F^\sharp Z)^H.
        \end{align*}

        The second summand in the second identity has zero trace in $Z=W=E_a$, since $\nabla_XF^\sharp$ is skew-adjoint. Hence
        \begin{align*}
            \Ric_{\tilde g}(X^H,X^H)
            &=
            \sum_a\epsilon^a\,
            \langle \Riem_{\tilde g}(E_a^H,X^H)X^H,E_a^H\rangle_{\tilde g}
            -
            \langle \Riem_{\tilde g}(\partial_\vphi,X^H)X^H,\partial_\vphi\rangle_{\tilde g}
            \\
            &=
            \sum_a\epsilon^a\,\langle \Riem_g(E_a,X)X,E_a\rangle_g
            -
            \frac14\sum_a\epsilon^a F(E_a,X)F(X,E_a)
            \\
            &\quad
            -
            \frac12\sum_a\epsilon^a F(E_a,X)F(X,E_a)
            +
            \frac14F^2(X,X)
            \\
            &=
            \Ric_g(X,X)-\frac12F^2(X,X),
        \end{align*}
        where we used
        \[
            F^2(X,X)
            =
            \langle(F^\sharp F^\sharp X)^H,X^H\rangle_{\tilde g}
            =
            -\sum_a\epsilon^a F(X,E_a)F(X,E_a).
        \]
        Moreover,
        \begin{align*}
            \Ric_{\tilde g}(X^H,\partial_\vphi)
            &=
            \sum_a\epsilon^a\,
            \langle \Riem_{\tilde g}(E_a^H,X^H)\partial_\vphi,E_a^H\rangle_{\tilde g}
            -
            \langle \Riem_{\tilde g}(\partial_\vphi,X^H)\partial_\vphi,\partial_\vphi\rangle_{\tilde g}
            \\
            &=
            -\frac12\sum_a\epsilon^a\,\langle(\nabla_{E_a}F^\sharp)X,E_a\rangle_g
            \\
            &=
            \frac12(\delta F)(X),
        \end{align*}
        where the last equality follows from the identity $\delta F=-\div F^\sharp$.
        Finally,
        \begin{align*}
            \Ric_{\tilde g}(\partial_\vphi,\partial_\vphi)
            &=
            \sum_a\epsilon^a\,
            \langle \Riem_{\tilde g}(E_a^H,\partial_\vphi)\partial_\vphi,E_a^H\rangle_{\tilde g}
            -
            \langle \Riem_{\tilde g}(\partial_\vphi,\partial_\vphi)\partial_\vphi,\partial_\vphi\rangle_{\tilde g}
            \\
            &=
            -\frac14\sum_a\epsilon^a\,\langle F^\sharp F^\sharp E_a,E_a\rangle_g
            \\
            &=
            \frac14\langle F,F\rangle .
        \end{align*}

        Since
        \[
            \alpha(X^H)=0,\qquad
            \alpha(\partial_\vphi)=1
            \qquad\text{and}\qquad
            \de\pi(\partial_\vphi)=0,
        \]
        formula~\eqref{eq:KKRic} follows by bilinearity and the fact that $T\tilde M$ is spanned by $\partial_\vphi$ and vectors of the form $v^H$ for $v \in TM$.
    \end{proof}

    In particular, if $(M,g)$ is Lorentzian and $V \in SM$, then the vector $\tilde V := V + (1+A(V))\partial_\vphi$ satisfies $\de\pi(\tilde V) = V$ and $\alpha(\tilde V) = 1$, so by~\eqref{eq:KKRic} and~\eqref{eq:Kadef},
    \[
        \Ric_{\tilde g}(\tilde V,\tilde V)
        =
        \Ric_g(V,V) - \tfrac12F^2(V,V) + \delta F(V) + \tfrac14\langle F,F\rangle
        =
        \Ric_F(V).
    \]

    \bibliographystyle{custom}
    \bibliography{literature}

\end{document}